%% file: main.tex
\documentclass{gtpart}
\usepackage{newtxtext}

\input{defs}

\usepackage{tikz}
\usepackage{tikz-cd} 
\usetikzlibrary{shapes.misc}
\usepackage{float}
\usepackage{pdfpages}
\usepackage{amscd}
\usepackage{dsfont,bbm}
\usepackage{amsmath, amsthm, amssymb, mathrsfs}
\usepackage[all]{xy}
\usepackage{CJK}
\usepackage[abs]{overpic}
\usepackage{grffile}
\usepackage{graphicx}
\usetikzlibrary{shapes.misc}
\usepackage{amsmath,amscd,dsfont}
\usepackage{amssymb}
\usepackage{float}
\usepackage{comment}
\usepackage{amsthm}
\usepackage{oldgerm}
\usepackage[margin=1.2in]{geometry}
\usepackage{multicol}
\usetikzlibrary{arrows,shapes,positioning}
\usetikzlibrary{decorations.markings}
\tikzstyle arrowstyle=[scale=1]
\tikzset{cross/.style={cross out, draw=black, minimum size=2*(#1-\pgflinewidth), inner sep=0pt, outer sep=0pt},
default radius will be 1pt. 
cross/.default={1pt}}
\tikzstyle directed=[postaction={decorate,decoration={markings,
    mark=at position .65 with {\arrow[arrowstyle]{stealth}}}}]
\tikzstyle reverse directed=[postaction={decorate,decoration={markings,
    mark=at position .65 with {\arrowreversed[arrowstyle]{stealth};}}}]
    \tikzset{cross/.style={cross out, draw=black, minimum size=2*(#1-\pgflinewidth), inner sep=0pt, outer sep=0pt},
cross/.default={1pt}}
\DeclareFontFamily{U}{stixtwobb}{}
\DeclareFontShape{U}{stixtwobb}{m}{n}{<->stix2-mathbb}{}
\DeclareMathAlphabet{\stixmathbb}{U}{stixtwobb}{m}{n}
\NewCommandCopy{\amsmathbb}{\mathbb}
\RenewDocumentCommand{\mathbb}{m}{{\ifstrequal{#1}{g}{\stixmathbb{g}}{\amsmathbb{#1}}}}

\hypersetup{pdftitle={Geometry from B-model categorical enumerative invariants},
            pdfauthor={Junwu Tu}}

\begin{document}

\title{Geometry from B-model categorical enumerative invariants}

\author{Junwu Tu}

\address{Junwu Tu, Institute of Mathematical Sciences, ShanghaiTech University,
Shanghai, 201210, China.}

\begin{abstract}
 Let $\widetilde{M}$ be a miniversal moduli space of pairs $(X,\Omega)$ consisting of a simply connected smooth projective Calabi-Yau threefold and a nowhere-vanishing holomorphic volume form on it. Following Witten's interpretation of Bershadsky-Cecotti-Ooguri-Vafa's holomorphic anomaly equation, Costello conjectured that the generating function of categorical enumerative invariants is a projectively flat section of a certain Fock bundle over $\widetilde{M}$.  In this paper, we prove Costello's conjecture. A similar consideration using holomorphic polarizations yields a canonical quantization of $\widetilde{M}$ in the sense of Kontsevich-Soibelman. Finally, we consider the moduli space $\mathcal{P}$ of extended Calabi-Yau structures consisting of triples $(X,\Omega,s)$ where $s$ is a splitting of the Hodge filtration. The space $\mathcal{P}$ forms a principal $G$-bundle over $\widetilde{M}$, whose geometry provides  a natural framework to study the holomorphic anomaly equation and the finite generation property of Yamaguchi-Yau.
\end{abstract}

\maketitle

\section{Introduction}\label{sec:introduction}
Let $\widetilde{M}$ be a miniversal moduli space of pairs $(X,\Omega)$, where $X$ is a simply connected smooth projective Calabi--Yau threefold and $\Omega$ is a nowhere-vanishing holomorphic volume form on $X$. The goal of this paper is to make use of the B-model categorical enumerative invariants (CEI)~\cite{Cos,CTEffective,AmoTu,ST} to construct intrinsic geometric structures on $\widetilde{M}$. In genus zero, it is well known that the enumerative data are essentially equivalent to the variation of Hodge structure on the middle cohomology bundle of the miniversal family. This yields a special (pseudo)-K\"ahler structure on $\widetilde{M}$  by the classic work of Freed~\cite{Fre}. In positive genera, the answer is expected to be a certain ``quantization'' of the moduli space $\widetilde{M}$~\cite{Wit,Cos,KonSoi}. In the following Theorem~\ref{thm:intro-background} and Theorem~\ref{thm:intro-quantization}, we shall make the meaning of ``quantization'' precise.

The construction of B-model CEI depends on the pair $(X,\Omega)$ and on a splitting of the Hodge filtration   of $X$ (see Definition~\ref{def:nc-splitting}). In the following theorem, we use the complex-conjugate splitting defined in Example~\ref{ex:ks-splitting}. This result was first observed by Witten~\cite{Wit} who gave an interpretation of the holomorphic anomaly equation~\cite{BCOV} through background independence of string theory.  Costello~\cite[Section~4.5]{Cos} formulated the corresponding conjecture in the context of CEI.

\begin{Theorem}[Background independence]\label{thm:intro-background}
There exists a projectively flat connection $\mathscr D^{\cF}$ on the Fock bundle $\cF$ over $\widetilde M$ such that the CEI generating potential $\Psi$ for the complex-conjugate splitting satisfies
\[
 \mathscr D^{\cF}\Psi=\alpha\Psi .
\]
\end{Theorem}

The connection $\mathscr D^{\cF}$ is defined in Equation~\eqref{eq:full-fock-connection}, the potential $\Psi$ in Equation~\eqref{eq:Psi}, and the $(1,0)$-form $\alpha$ in Equation~\eqref{eq:fock-genus-one-form}. The proof is given in Theorem~\ref{main-result-1}.

The theorem above may be viewed as a ``quantization'' of $\widetilde M$ using the globally defined complex-conjugate splitting. However, local flat holomorphic splittings arise naturally near a point of maximal unipotent monodromy in mirror symmetry. Thus, it would also be interesting to consider local holomorphic splittings over $\widetilde M$. At a point $x=(X,\Omega)$, let $\rho_s$ denote the Fock representation of the completed Weyl algebra $\mathbb W_x$ of $H^3(X,\mathbb C)$ determined by a splitting $s$. For the CEI potential $\Psi^{X,\Omega,s}$ defined by~\eqref{eq:Psi-s}, denote its annihilator left ideal by
\[
 J_x:=\{w\in\mathbb W_x\mid \rho_s(w)\Psi^{X,\Omega,s}=0\}.
\]

\begin{Theorem}[Quantization in holomorphic polarization]\label{thm:intro-quantization}
The ideal $J_x$ is independent of $s$. As $x$ varies, these ideals form a holomorphic left ideal $J\subset\mathbb W$ preserved by the Weyl connection $\mathscr D^{\mathbb W}$. This gives a quantization of $\widetilde M$ in the sense of Kontsevich--Soibelman~\cite[Definition~7.3.1]{KonSoi}. 
\end{Theorem}

We refer to Theorem~\ref{thm-main-2} for a more precise statement. A direct consequence of this theorem is the Weyl connection descends to a flat connection on the quotient $\mathbb{W}/J$. One can show its flat sections form a flat line bundle over $\widetilde{M}$ whose unique (up to scalar) flat section is given by the potential function of higher genus (with $g\geq 2$) CEI. See Theorem~\ref{thm:geometry-interpretation} for more details.  A related flat line bundle arises in Bridgeland's construction of the $\tau$-function of a Joyce structure~\cite[Section~6]{BriTau}, which recovers the Riemann--Hilbert $\tau$-functions of~\cite{Bri,Bri2} in the uncoupled case. It would be extremely interesting to study mirror symmetry in the global setting over these moduli spaces. 

The genus-one CEI also has a geometric application: they can be used to construct  a flat holomorphic connection on the canonical line bundle $K_{\widetilde M}$ (Proposition~\ref{prop:genus-one-descent}). Eriksson, Freixas i Montplet and Mourougane study the genus-one BCOV invariant defined using holomorphic analytic torsion~\cite{EFMBCOV,EFMmirror}. They use the Deligne--Riemann--Roch isomorphism to relate powers of the BCOV and Hodge lines~\cite[Proposition~F and Theorem~8.12]{EFDRR}.  See the remark following Proposition~\ref{prop:genus-one-descent} for a related discussion.

Finally, let us consider the moduli space $\mathcal{P}$ of {\sl extended Calabi--Yau structures}~\cite{AmoTu} consisting of triples $(X,\Omega,s)$ where a splitting of the Hodge filtration is added to the data.  Let us denote by $q:\mathcal P\to\widetilde M$ the canonical forgetful map. For an algebraic family, we show that $q$ is a Zariski locally trivial torsor under the homogeneous Givental group action (Lemma~\ref{lem:unipotent-splittings} and Theorems~\ref{thm:relative-splitting-torsor}--\ref{thm:zariski-splitting-torsor}). The Gauss--Manin connection induces a canonical Ehresmann connection on $q$. Write $d^{\mathrm{vert}}$ for the de Rham differential along the fibers of $q$. The following result is essentially Theorems~\ref{thm:universal-hae} and~\ref{thm:finite-generation}. 

\begin{Theorem}\label{thm:intro-universal}
The universal CEI satisfies the following two properties.
\begin{enumerate}
\item {\bf (Universal holomorphic anomaly equation.)} For $g\geq2$, we have
\[
 d^{\mathrm{vert}}\mathcal F_g
 =\frac12\sum_{a,b=0}^\mu Q(\Theta^{\mathcal P}e_a,e_b)
 \left(\partial_{x^a}\partial_{x^b}\mathcal F_{g-1}
 +\sum_{h=1}^{g-1}\partial_{x^a}\mathcal F_h\,
                  \partial_{x^b}\mathcal F_{g-h}\right).
\]
See Theorem~\ref{thm:universal-hae}(\ref{item:universal-genus}) for the notations used in the equation above.
\item {\bf (Finite generation.)} In a local chart $U\subset \widetilde M$, we have
\[
 \mathcal F_{g}\in \mathscr O(U)[S^{ij},S^i,S]_{\leq 3g-3},
 \qquad \deg S^{ij}=1,\quad \deg S^i=2,\quad \deg S=3,
\]
where the subscript bounds the weighted degree. Since $S^{ij}=S^{ji}$ for $1\leq i,j\leq h^{2,1}$, there are $(h^{2,1}+1)(h^{2,1}+2)/2$ independent propagator variables over $\mathscr O(U)$. 
\end{enumerate}
\end{Theorem}

{\bf Organization of the paper.} Section~\ref{sec:hodge-splittings} compares geometric and categorical Hodge splittings. We prove background independence in Section~\ref{sec:background-independence} and construct the Kontsevich--Soibelman quantization in Section~\ref{sec:deformation-quantization}. Section~\ref{sec:universal-cei} derives the universal anomaly equation and finite generation property.

{\bf Acknowledgments.}  I thank Andrei C\u ald\u araru and Yongbin Ruan for their continued encouragement to explore the B-model CEI, as well as for proposing several research problems in this direction. I also thank Kevin Costello for his comments on a preliminary version of this paper, as well as sharing his valuable thoughts on the subject.  I am also grateful to Dennis Eriksson and Gerard Freixas i Montplet for their help with the BCOV argument in the remark following Proposition~\ref{prop:genus-one-descent}. The project was partially supported by the National Key Research and Development Program of China No. 2023YFA1009803.

{\bf AI disclosure.} GPT 6.2 assisted with editing, sign corrections, and proofreading. Mathematically, the first four sections of the paper was done without AI, and was prepared as a natural continuation of our previous work~\cite{ST}.  AI was used in Section~\ref{sec:universal-cei} mainly on  differential geometry of principal G-bundles. The main ideas and proofs are from human: the interpretation of Bershadsky-Cecotti-Ooguri-Vafa's holomorphic anomaly equation in terms of background independence is due to Witten~\cite{Wit}, and its categorical formulation to Costello~\cite{Cos}; the author develops these ideas using the properties of CEI proved in~\cite{ST}. 

\section{Splittings of the Hodge filtration}\label{sec:hodge-splittings}

In this section, we recall the comparison between geometric and categorical splittings, following~\cite[Section 7]{ST}. 

\subsection{Splittings in geometry}\label{subsec:geometric-splittings}
Let $X$ be a smooth projective Calabi--Yau  $3$-fold over $\C$ with trivial fundamental group. Its Hodge diamond is
\[\begin{matrix}
 & & & \C & & & \\
 & & 0 &  & 0 && \\
 &  0 & & H^{2,2} & & 0 &\\
 H^{3,0} & & H^{2,1} & & H^{1,2} &&  H^{0,3} \\
 &  0 & & H^{1,1} & & 0 &\\
 & & 0 &  & 0 && \\
 & & & \C & & & \\
\end{matrix}\]
For each $0\leq p\leq 3$, the stupid truncation $\Omega_X^{\geq p}$ of the de Rham complex of $X$ induces the Hodge filtration on the $k$-th de Rham cohomology group of $X$ defined by
\[ F^p H^k(X,\C) := {\sf Im} \Big( \mathbb{H}^k(X, \Omega_X^{\geq p}) \to \mathbb{H}^k(X,\Omega_X^*)\Big) .\]
The associated graded pieces of the Hodge filtration are given by the Dolbeault cohomology groups $F^p H^k(X,\C)/F^{p+1} H^k(X,\C)\cong H^{k-p}(\Omega_X^p)$. Thus $H^3(X,\C)$ is the only cohomology group of $X$ with more than one nonzero Hodge summand. For $\alpha,\beta\in H^{3}(X,\C)$, we shall use the following normalized intersection form
\[ Q(a,b):= (2\pi i)^{-3}\int_{X^{\rm an}}\alpha\wedge \beta.\]
Since we are in odd dimension, the vector space $H^{3}(X,\C)$ endowed with the intersection form $Q$ is a symplectic vector space. We define a {\em splitting of the Hodge filtration} of $X$ to be a pair of data $(T,L)$ where 
\begin{itemize}
\item $T\subset F^{2} H^{3}(X,\C)$ splits following the short exact sequence
\[ 0 \to F^{3} H^{3}(X,\C) \to F^{2} H^{3}(X,\C) \to H^{1}(\Omega_{X}^{2}) \to 0;\]
\item  $L\subset H^{3}(X,\C)$ is a Lagrangian complement to the canonical Lagrangian subspace $F^2 H^{3}(X,\C)$.
\end{itemize}
\begin{Lemma}\label{lem:equiv-splitting}
A splitting of the Hodge filtration on $X$ is equivalent to an isomorphism
\[ \varphi: \bigoplus_{p=0}^{3} H^{3-p}(\Omega_X^{p})\cong H^{3}(X,\C) ,\]
of symplectic vector spaces which identifies $\bigoplus_{p\geq j}H^{3-p}(\Omega_X^p)$ with $F^jH^3(X,\C)$ for each $j$ and induces the identity on each associated graded piece.
\end{Lemma}
\begin{proof}
Write $F^p=F^pH^3(X,\C)$. Let $T$ be the chosen complement to $F^3$ in $F^2$ and $L$ the Lagrangian complement to $F^2$. Set
\[
 U^3=F^3,\qquad U^2=T,\qquad U^1=L\cap(F^3)^\perp,\qquad U^0=L\cap T^\perp.
\]
The pairing between $L$ and $F^2$ is perfect, hence $L=U^1\oplus U^0$. Since $F^1=(F^3)^\perp$, we obtain $F^p=\bigoplus_{j\geq p}U^j$ for every $p$. Each $U^p$ projects isomorphically to $F^p/F^{p+1}$, and the inverse maps define $\varphi$. Conversely, the images under $\varphi$ of the summands with $p=2$ and with $p\leq1$ recover $T$ and $L$, respectively.
\end{proof}

\begin{Example}\label{ex:ks-splitting}
There is a canonical splitting of the Hodge structure of $X$: the complex-conjugate splitting. Analytically, this is the Hodge decomposition 
\[ H^{3}(X,\C) \cong  \bigoplus_{p=0}^{3} H^{3-p}(\Omega_X^{p}),\]
using harmonic representatives of Dolbeault cohomology classes.
\end{Example}

Let us define a graded vector space
\begin{align*}
  G^{X}_{\bullet}&:= G^{X}_{0}\oplus G^{X}_{2} \oplus G^{X}_{4} \oplus G^{X}_{6},\\
  G^{X}_{2q} &:= H^{q}(\Omega_X^{3-q}).
\end{align*}
These are the associated graded pieces of the Hodge filtration on $H^{3}(X,\C)$, although endowed with a new degree assignment. Using the intersection form $Q$, we obtain a symmetric pairing on $G^{X}_{\bullet}$ by setting
\[ \langle \alpha,\beta\rangle := (-1)^{q_{\beta}}Q(\alpha,\beta),\qquad \beta\in H^{q_\beta}(\Omega_X^{3-q_\beta}).\]
Observe that the sign twist indeed makes the pairing above symmetric. Let $u$ be a formal variable of degree $2$. The homogeneous Givental group ${\sf Giv}_{X}$ associated with the pair $(G^{X}_{\bullet},\langle-,-\rangle)$ consists of degree-zero operator-valued polynomials $\mathbb{g}(u)\in \End(G^{X}_{\bullet})[u]$ of the form $\mathbb{g}(u)= \sum_{i\geq 0} \mathbb{g}_{i} u^{i}$ such that $\mathbb{g}_{0}=\id$ and
\[ \mathbb{g}(u) \mathbb{g}^{*}(-u)=\id,\]
where $\mathbb{g}^{*}(-u)= \sum_{i\geq 0} \mathbb{g}_{i}^{*} (-u)^{i}$ with the adjoint operator computed using the pairing $\langle-,-\rangle$.

\begin{Lemma}
Let $X$ be a smooth projective Calabi--Yau  $3$-fold over $\C$ with trivial fundamental group. Then the set of splittings of the Hodge filtration on $X$ is a torsor under the Givental group ${\sf Giv}_{X}$.
\end{Lemma}
\begin{proof}
For two splittings $\varphi,\varphi'$ as in Lemma~\ref{lem:equiv-splitting}, the map $A=(\varphi')^{-1}\varphi$ preserves the filtration and induces the identity on its graded pieces. Write $A=\sum_{k=0}^3A_k$, where $A_k$ maps $G^X_{2q}$ to $G^X_{2(q-k)}$ and $A_0=\id$. Put $\mathbb{g}(u)=\sum_k A_k u^k$. For $x\in G^X_{2q}$ and $y\in G^X_{2r}$, only terms with $k+l=q+r-3$ occur in $\langle \mathbb{g}(u)x,\mathbb{g}(-u)y\rangle$. The sign $(-1)^l$ from the second argument combines with $(-1)^{r-l}$ from its pairing to give $(-1)^r$. Thus the symplectic condition for $\mathbb{g}$ is equivalent to $Q(Ax,Ay)=Q(x,y)$ for all $x,y$. Conversely, evaluation at $u=1$ recovers such an $A$ from any $\mathbb{g}\in{\sf Giv}_X$. These operations respect composition, so there is exactly one $\mathbb{g}$ such that $\varphi'=\varphi\,\mathbb{g}(1)^{-1}$.
\end{proof}

\subsection{Splittings in nc-geometry}\label{subsec:nc-splittings}

To obtain CEI we also need to choose a splitting~\cite{Cos,CalTu2} of the nc-Hodge filtration of a dg enhancement $\mathcal{C}_{X}$ of $D^{b}({\sf Coh}(X))$. 
Recall that $L^{\mathcal{C}_{X}}:=C_\bullet(\mathcal{C}_{X})[3]$ denotes the shifted Hochschild chain complex of $\mathcal{C}_{X}$, and $L^{\mathcal{C}_{X}}_+=L^{\mathcal{C}_{X}}[[u]]$ is the shifted negative cyclic chain complex. The latter is endowed with the equivariant differential $b+uB$. Observe that the natural projection map $L^{\mathcal{C}_{X}}_+ \ra L^{\mathcal{C}_{X}}$ is a map of complexes. The Mukai pairing induces, by sesquilinear extension, the chain-level higher residue pairing 
$\langle-,-\rangle_{\sf hres}  : L^{\mathcal{C}_{X}}_+ \otimes L^{\mathcal{C}_{X}}_+ \to \mathbb{C}[[u]]$
with 
\begin{equation}
%	\langle-,-\rangle_{\sf hres} & : L^A_+ \otimes L^A_+ \to \mathbb{C}[[u]],\\
\label{higher-residue-pairing}
\langle u^k x, u^l y\rangle_{\sf hres}:= (-1)^k\langle x, y\rangle_{\sf Muk}\cdot u^{k+l}.
\end{equation}
On a model with finite-dimensional morphism spaces, this chain map induces the higher residue pairing~\cite[Definition~5.33 and Proposition~5.36]{She}. Our convention applies $u\mapsto -u$ in the first argument, as in~\cite[eq.~(2.28)]{ST}. We write
$$\langle-,-\rangle_\hres : H_\bullet(L^{\mathcal{C}_{X}}_+)\otimes H_\bullet(L^{\mathcal{C}_{X}}_+) \to \mathbb{C}[[u]].$$

Recall the Todd-twisted HKR isomorphism of Calaque--Rossi--Van den Bergh~\cite[Theorem~1.4]{CRV}
\begin{equation}\label{eq:todd-hkr}
 J_*=\sqrt{\operatorname{td}(X)}\wedge I_{\rm HKR}
 \colon HH_k(\mathcal C_X)\xrightarrow{\ \sim\ }
 \bigoplus_{p-q=k} H^q(X,\Omega_X^p).
\end{equation}
At $u=0$, the comparison of higher residue pairings~\cite[Theorem~0.1]{Tu3} gives, in dimension three,
\[
 \langle x,y\rangle_{\sf Muk}
 =\operatorname{Tr}_X\bigl(J_*(x)\wedge J_*(y^\vee)\bigr).
\]
Here $\vee$ is induced by passage to the opposite category and acts under HKR by $(-1)^p$ on $p$-forms. On middle cohomology the Todd twist acts as the identity since $c_1(X)=0$. Thus for $J_*(x)\in H^3(X,\C)$ and $J_*(y)\in H^{p,q}(X)$ with $p+q=3$, we obtain
\begin{equation}\label{eq:tu-pairing}
 \langle x,y\rangle_{\sf Muk}
 =(-1)^p\operatorname{Tr}_X\big(J_*(x)\wedge J_*(y)\big)=(-1)^q Q\big(J_*(x),J_*(y)\big).
\end{equation}
Indeed, $p+q=3$ and the algebraic trace satisfies $\operatorname{Tr}_X(a\wedge b)=-Q(a,b)$ for $a,b\in H^3(X,\C)$~\cite[eq.~(1)]{Tu3}. This gives the symmetric pairing of Section~\ref{subsec:geometric-splittings}.

\begin{Definition}
\label{def:nc-splitting}
A splitting of the non-commutative Hodge filtration of ${\mathcal{C}_{X}}$ is given by
a map of $\Z$-graded vector spaces
$ s:H_\bullet(L^{\mathcal{C}_{X}})\ra H_\bullet(L^{\mathcal{C}_{X}}_+) $
satisfying the following two conditions:
\begin{itemize}
\item[S1.] {\em (Splitting condition.)} The map $s$ splits the canonical projection
  $H_\bullet(L^{\mathcal{C}_{X}}_+) \ra H_\bullet(L^{\mathcal{C}_{X}})$.
\item[S2.] {\em (Lagrangian condition.)} For any $x,y\in H_\bullet(L^{\mathcal{C}_{X}})$, we have 
  $\langle s(x),\, s(y)\rangle_{\sf hres} = \langle
  x,\,y\rangle_\Muk.$
\end{itemize}
\end{Definition}

Such a splitting exists by Kaledin's degeneration theorem for smooth proper $\mathbb Z$-graded dg algebras~\cite[Theorem~5.4]{KalDeg,Kal}.

\begin{Lemma}[{\cite[Section~7.2, Lemma~7.5]{ST}}]\label{lem:comparison-splittings}
The comparison isomorphism $\mathrm{HP}_{\sf odd}(\mathcal C_X)\cong H^3(X,\C)$ induces a canonical bijection between the splittings $s$ of the nc-Hodge filtration in Definition~\ref{def:nc-splitting} and the symplectic splittings $\varphi$ of the Hodge filtration in Lemma~\ref{lem:equiv-splitting}. Under this bijection the Blanc--To\"en splitting $s^{\sf BT}$ corresponds to the Hodge decomposition $U^p=H^{p,3-p}(X)$. Its two complements are $T=H^{2,1}(X)$ and $L=\overline{F^2H^3(X,\C)}$.
\end{Lemma}

\begin{Remark}
Under this comparison we shall identify nc-Hodge splittings with geometric splittings. When the context is clear, we shall write $\mathbb{g}$ both for a homogeneous Givental group element $\mathbb{g}(u)$ and for the corresponding symplectic automorphism $\mathbb{g}(1)$.
\end{Remark}

\section{Witten's background independence}\label{sec:background-independence}

In this section, we construct a Fock bundle $\mathcal{F}$ together with a projectively flat connection on it. Then we proceed to prove Theorem~\ref{thm:intro-background}. 

\subsection{The framework of special K\"ahler geometry}\label{subsec:special-kahler}

We recall the basic elements of special K\"ahler geometry and its natural appearance in the study of moduli spaces of smooth projective Calabi--Yau $3$-folds. We shall mainly follow the references~\cite{BCOV,Liu,KZ}.

Consider a miniversal family of smooth projective Calabi--Yau $3$-folds with a smooth base
\[ p: \mathfrak{X} \ra M.\]
Miniversality means that the Kodaira--Spencer map 
\[ {\sf KS}: T M \ra R^1p_*T_{\mathfrak{X}/M}\]
is an isomorphism. The associated variation of Hodge structure~\cite{Gri1} consists of the following data.

\begin{enumerate}
    \item[(i)] Denote the {\sl vacuum line bundle} by
\[ \mathbb{L}:= p_*\omega_{\mathfrak{X}/M}.\]
This is a line bundle whose fiber at a point $m\in M$ is given by $H^0(\omega_{\mathfrak{X}_m})$. Its underlying $C^\infty$ bundle is denoted by $\sL$.
\item[(ii)] Denote the middle cohomology bundle by $\bbH:=R^3p_*\mathbb{C}\otimes_\mathbb{C} \cO_M$. It carries the Hodge filtration
\[ F^3\bbH= \bbL \subset F^2\bbH \subset F^1\bbH \subset F^0\bbH =\bbH.\]
The $C^\infty$ versions of these will be denoted by $F^k\cH$ with $k=0,1,2,3$. Its associated graded pieces are $\bbH^{i,3-i}:= F^{i}\bbH/F^{i+1}\bbH$ with $i=3,2,1,0$. The complex conjugate splitting of the Hodge filtration yields a $C^\infty$ isomorphism of vector bundles:
\[ \cH \cong \cH^{3,0} \oplus \cH^{2,1} \oplus \cH^{1,2} \oplus \cH^{0,3}.\]
\item[(iii)] Write $\nabla=\nabla^\GM$ for the Gauss--Manin connection on $\cH$. In the Hodge decomposition, Griffiths' transversality gives
\begin{equation}\label{eq:gm-decomposition}
 \nabla = D + C + \overline{D} +\overline{C},
 \end{equation}
where $D$ and $\overline D$ are the $(1,0)$ and $(0,1)$ parts of the connection preserving the Hodge summands, and
\begin{align*}
C &\in \Omega_M^{1,0}\Big(\bigoplus_{p+q=3}\underline{\Hom}(\cH^{p,q},\cH^{p-1,q+1})\Big),\\
\overline{C} &\in \Omega_M^{0,1}\Big(\bigoplus_{p+q=3}\underline{\Hom}(\cH^{p,q},\cH^{p+1,q-1})\Big).
\end{align*}
The flatness of $\nabla^\GM$ gives the $tt^*$ identities~\cite{BCOV,KZ}. 
\item[(iv)] Let $Q$ be the normalized intersection form of Section~\ref{subsec:geometric-splittings}. By the Hodge--Riemann relations, the Hermitian form $(a,b)\mapsto Q(a,\overline b)$ is positive definite on $\cH^{3,0}$ and negative definite on $\cH^{2,1}$.
\end{enumerate}

Following~\cite{Fre}, let us set 
\[ \widetilde{M}:= \{(m,t)|m\in M, t\in H^0(\mathfrak{X}_m,\omega_{\mathfrak{X}_m}), t\neq 0\}.\]
In other words, $\widetilde{M}$ is the total space of the vacuum line bundle $\mathbb{L}$ with the zero section removed. Denote by $\pi: \widetilde{M} \ra M$ the canonical projection map. This is a $\mathbb{C}^*$-bundle over $M$. The pull-back line bundle $\pi^*\bbL$ has a tautological section $\Omega\in \Gamma(\widetilde{M}, \pi^*\bbL)$. Denote the pull-back of the Gauss--Manin connection by $\widetilde{\nabla}$. By the miniversality condition, differentiating the tautological section induces an isomorphism of holomorphic vector bundles:
\begin{align*}
\widetilde{\nabla} \Omega &: T_{\widetilde{M}} \longrightarrow \pi^*F^2\bbH.
\end{align*}
Taking the direct sum with its complex conjugate gives an isomorphism of smooth complex vector bundles, which we still denote by
\begin{equation}\label{eq:iso-freed}
\widetilde{\nabla} \Omega: T^\C_{\widetilde{M}} \longrightarrow \pi^*\cH.\end{equation}
Let $\widetilde\omega$ denote the pull-back of $Q$ by~\eqref{eq:iso-freed}. We use the normalization $-i\widetilde\omega$ for Freed's real special pseudo-K\"ahler form on $\widetilde M$~\cite{Fre}.

For later use, we write down various tensors in local coordinates following~\cite{BCOV,KZ,Liu}. By choosing a local holomorphic section $\tau$ of the vacuum line bundle $\mathbb{L}$ and local coordinates $z_1,\ldots,z_\mu$ on $M$, where $\mu=\dim M$, we obtain local coordinates $\lambda,z_1,\ldots,z_\mu$ on $\widetilde{M}$ so that the tautological section $\Omega=\lambda \cdot \tau$. Define the K\"ahler potential function
\[ K:= - \log Q(\tau,\overline\tau).\]
Write $\partial_i=\partial/\partial z_i$ and $K_i=\partial_iK$. A local smooth frame of $T^{1,0}\widetilde M$ is
\begin{equation}\label{eq:local-frame} f_0= \lambda \partial_\lambda,\; f_1= \partial_1 + K_1\lambda\partial_\lambda,\ldots,f_\mu= \partial_\mu+ K_\mu\lambda \partial_\lambda. \end{equation}
In this frame, we have
\begin{itemize}
\item We normalize the Hodge metric by $Q$. Its coefficients in this frame are
\begin{equation}~\label{eq:local-omega} g_{0\bar0}=\widetilde\omega(f_0,\overline f_0),\qquad g_{i\bar j}=-\widetilde\omega(f_i,\overline f_j),\quad i,j>0,
\end{equation}
with $g_{0\bar j}=g_{j\bar0}=0$ for $j>0$.
\item The connection preserving the Hodge summands has curvature
\[[D_i,\overline{D}_{\overline{j}}] f_0 = G_{i\overline{j}} f_0,\;\; [D_i,\overline{D}_{\overline{j}}] f_k = R_{ki\overline{j}}^lf_l + G_{i\overline{j}}f_k.\]
Here $G_{i\overline{j}}=\db_{\overline{j}}\partial_i K$ is the curvature of $\bbL$ and $R$ is the curvature tensor of the Weil--Petersson metric on $M$. The additional term on the marginal summand comes from the factor $g_{0\overline0}$ in $g_{i\overline j}=g_{0\overline0}G_{i\overline j}$.
\item We shall also make use of the local expressions of the operators $C$ and $\overline{C}$. For example, we have
\[ C_i f_j = C_{ij}^{\overline{k}} \overline{f_k}, \;\; C_i f_0 = f_i.\]
The coefficients $C_{ij}^{\bar k}$ are those of the Gauss--Manin connection in this frame.
\end{itemize}
For more details we refer to~\cite{BCOV,KZ,Liu}.

\subsection{Weyl and Fock bundles}\label{subsec:weyl-fock-bundles}

We form the completed Weyl algebra $\mathcal W$ of $\Omega^{\mathbb C}_{\widetilde M}$ over $\mathbb C[[\hbar]]$ with relations
\[
 [a,b]=-\hbar\,\widetilde\omega^{-1}(a,b).
\]
Here and throughout, $\hbar$ is the genus parameter of the CEI potential. Write $e_a,\overline e_a$ for the coframe dual to $f_a,\overline f_a$ in~\eqref{eq:local-frame}. By~\eqref{eq:tu-pairing} and~\eqref{eq:local-omega}, the Mukai pairing has coefficients $-g_{a\bar b}$ on the radial and marginal blocks. Write $g^{a\bar b}$ for the inverse coefficients, so that $\sum_b g_{a\bar b}g^{c\bar b}=\delta_a^c$. Lowering and raising a Yukawa index with the Mukai pairing gives
\[
 C_{ijk}=-C_{ij}^{\bar l}g_{k\bar l},\qquad
 \overline C_{\bar j}^{kl}=-\overline C_{\bar j\bar m}^{k}g^{l\bar m}.
\]
The Weyl relations become
\begin{equation}\label{eq:commutator-weyl}
 [e_0,\overline e_0]=-\hbar g^{0\bar0},\qquad
 [e_i,\overline e_j]=\hbar g^{i\bar j}.
\end{equation}

Now, observe that the Gauss--Manin connection $\widetilde{\nabla}$ preserves $\widetilde{\omega}$ and hence induces a well-defined flat connection on the Weyl bundle. There is another operator $\delta$ on the Weyl bundle introduced by Fedosov in his seminal work on deformation quantization~\cite{Fed}. We only add the $(1,0)$ part of Fedosov's Koszul operator to the Gauss--Manin connection to form a Fedosov-type connection 
\[ \mathscr{D}:= \delta^{(1,0)}+ \widetilde{\nabla}\]
on the Weyl bundle $\cW$. In local coordinates, the operator $\delta^{(1,0)}$ acts by
\begin{equation}\label{eq:koszul-operator}
 \delta^{(1,0)}_{\lambda\partial_\lambda}= \frac{\partial}{\partial e_0},\;\;\; \delta^{(1,0)}_{\partial_j}=\frac{\partial}{\partial e_j}- K_j\frac{\partial}{\partial e_0},\end{equation}
as derivations of the Weyl algebra.

\begin{Lemma}
The connection $\mathscr{D}$ is flat.
\end{Lemma}

\begin{proof}
Both operators $\delta^{(1,0)}$ and $\widetilde{\nabla}$ square to zero. It suffices to prove that $[\delta^{(1,0)},\widetilde{\nabla}]=0$. The identity $[\delta^{(1,0)},\widetilde{\nabla}^{(1,0)}]=0$ is the torsion-free property of $\widetilde{\nabla}$, which was proved in~\cite[Proposition~4.6(a)]{Fre}. The other identity $[\delta^{(1,0)},\widetilde{\nabla}^{(0,1)}]=0$ is a direct check using the local formula of $\delta^{(1,0)}$.
\end{proof}

Next, let us define the Fock bundle by
\begin{align*}
& \cF := \mathcal{W}/\big(\Omega^{(0,1)}_{\widetilde{M}}\big)_L,\\
& \big(\Omega^{(0,1)}_{\widetilde{M}}\big)_L := \mbox{The left ideal generated by \;} \Omega^{(0,1)}_{\widetilde{M}} \mbox{ in } \mathcal{W}.
\end{align*}
By construction, the Fock bundle $\cF$ is a left $\mathcal{W}$-module. Furthermore, since the subspace $\Omega^{(1,0)}_{\widetilde{M}}$ is a canonical complementary Lagrangian subspace to $\Omega^{(0,1)}_{\widetilde{M}}$, we obtain an isomorphism by the following composition:
\begin{align}\label{eq:fock-bundle}
\widehat{S} (\Omega^{(1,0)}_{\widetilde{M}})[[\hbar]] &\ra \mathcal{W}  \twoheadrightarrow \cF.
   \end{align} 
Under this isomorphism, in local coordinates, the Fock representation is explicitly given by
\[
 e_a(f)=e_af,\qquad
 \overline e_0(f)=\hbar g^{0\bar0}\frac{\partial f}{\partial e_0},\qquad
 \overline e_j(f)=-\hbar g^{i\bar j}\frac{\partial f}{\partial e_i}.
\]
This action satisfies the commutator relations in Equation~\eqref{eq:commutator-weyl}. However, observe that since the Gauss--Manin connection decomposes as $\nabla = D + C + \overline{D} +\overline{C}$ in Equation~\eqref{eq:gm-decomposition}, the subspace $\Omega^{(0,1)}_{\widetilde{M}}$ is not preserved by $C$. Hence the connection $\mathscr{D}$ on the Weyl bundle does not descend to the Fock bundle in an obvious way.

To remedy this, it is natural to use methods from geometric quantization. We follow Givental~\cite{Giv} and the exposition in~\cite[Appendix~A]{Lee}. For an infinitesimal symplectic operator $A:\Omega^\C_{\widetilde{M}} \ra \Omega^\C_{\widetilde{M}}$, we define its quantization on $\cF[\hbar^{-1}]$. There is a unique $I_A\in\hbar^{-1}\mathcal W$ such that $\hbar I_A$ is a normally ordered homogeneous quadratic in the fiber generators and $[I_A,-]$ restricts to $A$ on $\Omega^\C_{\widetilde M}$. Normal ordering places the $e$'s to the left of the $\overline e$'s. We set 
\begin{equation}\label{eq:quantization-operator}
\widehat{A}(f) := I_A\cdot f,
\end{equation} 
via the Fock representation of $\mathcal{W}$ on $\cF$.

This quantization procedure defines a linear map denoted by
\[ \widehat{\;}: {\sf sp}(\Omega_{\widetilde{M}}^\C,\widetilde{\omega}^{-1}) \ra \End (\cF[\hbar^{-1}]).\]
We make two remarks about this map. First, it relies on the splitting $\Omega^\C_{\widetilde{M}}\cong \Omega_{\widetilde{M}}^{(1,0)}\oplus \Omega_{\widetilde{M}}^{(0,1)}$, since we have ordered the $e$'s to the left of $\overline{e}$'s in its construction. The failure of this map to preserve brackets is measured by
\[ \mathcal{C}(A,B):= [\widehat{A},\widehat{B}]-\widehat{[A,B]}\]
known as the {\em Japanese cocycle}. It can be nonzero only when $A,B\in {\sf sp}(\Omega_{\widetilde{M}}^\C,\widetilde{\omega}^{-1})$ have mixed components in the splitting above. More precisely, if we have $A\in \Hom (\Omega_{\widetilde{M}}^{(1,0)}, \Omega_{\widetilde{M}}^{(0,1)})$ and $B\in \Hom (\Omega_{\widetilde{M}}^{(0,1)}, \Omega_{\widetilde{M}}^{(1,0)})$, then one can check directly that we have
\begin{equation}~\label{eq:cocycle}
 \mathcal{C}(A,B)=-\mathcal{C}(B,A)=-\frac{1}{2} {\sf Tr}(B\circ A).
\end{equation}
This determines the only nonzero pair of blocks of $\mathcal{C}$.

Continuing with the construction of a natural connection on the Fock bundle, recall from Equation~\eqref{eq:gm-decomposition} the Gauss--Manin connection $\widetilde{\nabla}$ on $\Omega^\C_{\widetilde{M}}$ is decomposed as
\[ \widetilde{\nabla} = D^{(1,0)}+D^{(0,1)}+ C + \overline{C}.\]
Here $D^{(1,0)}+D^{(0,1)}$ is the connection preserving each Hodge summand. Projecting $\widetilde\nabla$ to the two larger summands of types $(1,0)$ and $(0,1)$ gives the Levi--Civita connection~\cite[eqs.~(1.29)--(1.31)]{Fre}. Since the Hodge-diagonal connection preserves $\widetilde\omega$, the operators $C$ and $\overline C$ are infinitesimally symplectic. 

To compute $\widehat C$ and $\widehat{\overline C}$, write $C$ and $\overline C$ in the dual frame.
\begin{align}\label{eq:C-formula}
\begin{split}
C ( e_j ) &= - e_0 dz_j\\
C ( \overline{e_j} ) &= - C^{\overline{j}}_{i,k} e_k dz_i\\
C ( \overline{e_0} ) &= - G_{i \overline{j}} \overline{e_j} dz_i\\
\overline{C} (\overline{e_j}) & =  -\overline{e_0} d\bar z_j\\
\overline{C}(e_l) & = - \overline{C}^l_{\overline{k},\overline{j}} \overline{e}_jd\bar z_k\\
\overline{C}(e_0)&=-G_{i\overline{j}}e_i d\bar z_j.
\end{split}
\end{align}
Normal ordering gives
\begin{align*}
I_{C_i} & = \frac{g_{i\overline{j}}}{\hbar} e_0 \overline{e_j}+\frac{1}{2\hbar}C_{ijk} e_je_k\\
I_{\overline{C_j}} & = -\frac{g_{i\overline{j}}}{\hbar} e_i \overline{e_0} -\frac{1}{2\hbar} \overline{C}_{\overline{j}\overline{k}\overline{l}} \overline{e_k}\overline{e_l}.
\end{align*}
Thus, the associated operators are
\begin{align}\label{eq:fock-connection}
\begin{split}
\widehat{C_i} & = -e_0 \frac{\partial}{\partial e_i} + \frac{1}{2\hbar}C_{ijk} e_je_k \\
\widehat{\overline{C_j}} & =  -G_{i\overline{j}} e_i \frac{\partial}{\partial e_0} - \frac{\hbar}{2} \overline{C}^{kl}_{\overline{j}} \frac{\partial^2}{\partial e_k \partial e_l}
\end{split}
\end{align}
Finally, we use these two operators to define a Fedosov connection on the Fock bundle by setting 
\begin{equation}\label{eq:full-fock-connection}
 \mathscr{D}^\cF := \delta^{(1,0)} + D^{(1,0)}+\widehat{C}+D^{(0,1)}+\widehat{\overline{C}}.
\end{equation}
We remark that the operator $\delta^{(1,0)}$ is the same as in Equation~\eqref{eq:koszul-operator}. In the frame $\{e_0,e_1,\ldots,e_\mu\}$ the Hodge-diagonal component $D^{(0,1)}$ acts on coefficients by $\db$. The off-diagonal variation of this moving frame contributes to~\eqref{eq:fock-connection}.

\begin{Lemma}\label{lem:curvature}
The connection $\mathscr{D}^\cF$ is projectively flat with curvature $2$-form given by \[\frac{1}{2}\big( R^k_{ki\overline{j}}+(\mu+1)G_{i\overline{j}}\big)dz_i\wedge \overline{dz_{j}}=\frac{1}{2}{\sf Ric}(-i\widetilde\omega).\]
Here ${\sf Ric}(-i\widetilde\omega)$ denotes the Chern curvature of the anticanonical line bundle $K_{\widetilde M}^{-1}=\det T^{1,0}\widetilde M$ with the metric induced by the special pseudo-K\"ahler metric. 
\end{Lemma}

\begin{proof}
We use the commutator formula~\eqref{eq:cocycle} to compute $[\mathscr{D}^\cF_{\overline{j}},\mathscr{D}^\cF_i]$ which gives
\[-\frac{\hbar}{2} \overline{C}^{ab}_{\overline{j}} \frac{\partial^2}{\partial e_a \partial e_b}( \frac{1}{2\hbar}C_{ikl} e_ke_l ) =- \frac{1}{4}\overline{C}^{ab}_{\overline{j}}C_{ikl} (\delta_{ak}\delta_{bl}+\delta_{al}\delta_{bk})=- \frac{1}{2}\overline{C}^{kl}_{\overline{j}}C_{ikl} \]
Hence its curvature is computed as
\begin{align*}
 - \frac{1}{2}\overline{C}^{kl}_{\overline{j}}C_{ikl} \; d\overline{z_j} \wedge dz_i = \frac{1}{2} C_{ik}^{\overline{l}} \overline{C}^k_{\overline{j}\overline{l}} \;dz_i\wedge d\overline{z_j}
\end{align*}
Recall the special K\"ahler identity:
\[ C_{ik}^{\overline{l}} \overline{C}_{\overline{j}\overline{l}}^m = R_{ki\overline{j}}^m +G_{i\overline{j}} \delta_k^m +G_{k\overline{j}}\delta_i^m.\]
Taking the trace over $k$ and $m$ gives
\[ C_{ik}^{\overline{l}} \overline{C}^k_{\overline{j}\overline{l}}=R^k_{ki\overline{j}}+(\mu+1)G_{i\overline{j}} \]
This shows that the curvature of $\mathscr{D}^\cF$ is given by
\[ \frac{1}{2}\big( R^k_{ki\overline{j}}+(\mu+1)G_{i\overline{j}}\big)\;dz_i\wedge d\overline{z_j}.\]
\end{proof}

\subsection{Background independence of categorical enumerative invariants}\label{subsec:cei-background-independence}

Recall from~\cite{Cos,CTEffective} that categorical enumerative invariants (CEI for short) are certain invariants associated with a triple $(\cC,\Omega,s)$ consisting of
\begin{itemize}
\item a smooth and proper $A_\infty$-category $\cC$ over $\mathbb{C}$, 
\item a Calabi-Yau structure $\Omega\in HC^-_d(\cC)$ in the negative cyclic homology of $\cC$ of degree $d$,
\item a choice of splitting of the nc-Hodge filtration of $\cC$ (see Definition~\ref{def:nc-splitting}) denoted by $s$.
\end{itemize}
Then these invariants take the following form:
\[\langle \alpha_1 \psi^{k_1},\ldots, \alpha_n \psi^{k_n}\rangle_{g, n}^{\cC,\Omega,s} \in \mathbb{C},\]
with $\alpha_1,\ldots,\alpha_n$ elements in the shifted Hochschild homology group $HH_\bullet(\cC)[d]$, 
 $k_1,\ldots,k_n\in \mathbb{N}$, and the pair of integers $(g,n)$ be stable, i.e. $2g-2+n>0$. The variable $\psi$ is a formal symbol, and is chosen to match the $\psi$-classes in Gromov-Witten theory.

For each $(X,\Omega)\in\widetilde M$ we take the triple $(\mathcal C_X,\Omega,s^{\sf BT})$. Here $\mathcal C_X$ is the dg enhancement of $D^b({\sf Coh}(X))$ in Section~\ref{subsec:nc-splittings}. And $\Omega$ is a Calabi-Yau structure on $\mathcal C_{X}$. Under the HKR isomorphism~\eqref{eq:todd-hkr}, this is the same as a choice of holomorphic volume form on $X$. By Lemma~\ref{lem:comparison-splittings}, the Blanc--To\"en splitting $s^{\sf BT}$ corresponds to the complex-conjugate splitting of $H^3(X,\C)$. For the family version of CEI, we use the construction of Shen and Tu~\cite[Section~7.1]{ST}.

Let $\cF$ be the Fock bundle~\eqref{eq:fock-bundle} with connection $\mathscr D^\cF$ given by~\eqref{eq:full-fock-connection}. In the coframe $e_0,\ldots,e_\mu$ dual to~\eqref{eq:local-frame}, we define for each stable pair $(g,n)$
\begin{equation}\label{eq:g-n-function}
F_{g,n}:= \sum_{k_0+k_1+\cdots+k_\mu=n} \langle (\psi\cdot \Omega)^{k_0}, (-\KS(\partial_1)\lrcorner\Omega)^{k_1},\ldots,(-\KS(\partial_\mu)\lrcorner\Omega)^{k_\mu}\rangle_g \prod_{j=0}^\mu \frac{e_j^{k_j}}{k_j!}.\end{equation}
We then set the total potential as
\begin{equation}\label{eq:Psi}
 \Psi:= \exp\big(\sum_{g,n} F_{g,n}  \cdot \hbar^{g-1} + \log(1-e_0)\big).
 \end{equation}
 In this equation, we abbreviated  $\langle-\rangle_g$ for $\langle-\rangle_{g,n}^{\mathcal C_X,\Omega,s^{\sf BT}}$. Via the HKR isomorphism~\eqref{eq:todd-hkr} we regard $\Omega$ and $\KS(\partial_i)\lrcorner\Omega$ as classes in $HH_3(\mathcal C_X)$ and $HH_1(\mathcal C_X)$, respectively.
 
The logarithm term is the genus-one correction in the comparison of Givental and geometric quantization after restriction to the insertions in $F_{g,n}$~\cite[Theorem~3]{CGL}. More conceptually~\footnote{This is suggested by Costello.}, one may consider the Givental's dilaton shift~\cite[Section~2.2]{Giv} which replaces the variable $e_0$ of the insertion $\Omega\psi$ (cf.~\cite[Theorem~3.5]{ST}) by $e_0-1$. Since the shifted coordinate acts by multiplication, we have
\[
 Z:=\exp\Bigl(\sum_{g,n}\hbar^{g-1}F_{g,n}\Bigr),
 \qquad \Psi=-\widehat{(e_0-1)}\,Z=(1-e_0)Z.
\]

We also note that for $\Psi$ to be well-positioned,  we need to use the completion of $\cF[\hbar^{-1}]$ in total degree, with $\deg e_a=1$ and $\deg\hbar=2$. Each stable term $\hbar^{g-1}F_{g,n}$ has positive degree $2g-2+n$, and only finitely many stable pairs have any given degree. Thus the exponential in~\eqref{eq:Psi} is defined. When acting on CEI states we shall use this completed Fock bundle, with no further explanations. Now we prove Theorem~\ref{thm:intro-background}.

\begin{Theorem}\label{main-result-1}
    The B-model partition function $\Psi$ is a projectively flat section of the Fock bundle. More precisely, we have
    \[ \mathscr{D}^\cF\Psi = \alpha\cdot \Psi,\]
    where the $(1,0)$-form $\alpha$ on $\widetilde M$ is defined by
    \begin{equation}\label{eq:fock-genus-one-form}
     \alpha=\delta^{(1,0)}(F_{1,1}-e_0).
    \end{equation}
\end{Theorem}

In the remaining part of this section, we prove Theorem~\ref{main-result-1}. We may decompose the connection $\mathscr{D}^\cF := \delta^{(1,0)} + D^{(1,0)}+\widehat{C}+D^{(0,1)}+\widehat{\overline{C}}$ into its $(0,1)$ and $(1,0)$ parts.
    \begin{align*}
        (\mathscr{D}^\cF)^{(0,1)}& := D^{(0,1)}+\widehat{\overline{C}},\\
        (\mathscr{D}^{\cF})^{(1,0)}& := \delta^{(1,0)} + D^{(1,0)}+\widehat{C}.
    \end{align*}
The equation $\mathscr{D}^\cF\Psi = \alpha\cdot \Psi$ is equivalent to
    \begin{align*}
        (\mathscr{D}^\cF)^{(0,1)}\Psi& = 0,\\
        (\mathscr{D}^{\cF})^{(1,0)}\Psi& = \alpha\cdot \Psi.
    \end{align*}
 In the following two propositions, we prove these two equations.

\begin{Proposition}\label{prop:hae1}
The equation $(\mathscr{D}^\cF)^{(0,1)}\Psi = 0$ holds. 
\end{Proposition}

\begin{proof}
This equation is equivalent to the identity
\begin{align}~\label{eq:hae1}
\begin{split}
 \overline{\partial}_{\overline{j}} F_{g,n} &=G_{i\overline{j}} e_i \big(\frac{\partial F_{g,n}}{\partial e_0}-\delta_g^1 e_0^{n-1}\big)+
 \frac{1}{2}\overline{C}^{kl}_{\overline{j}} \cdot \big( \frac{\partial^2 F_{g-1,n+2}}{\partial e_k\partial e_l}  +  \sum_{\substack{g'+g''=g,\\n'+n''=n+2}}   \frac{\partial F_{g',n'}}{\partial e_k } \frac{\partial F_{g'',n''}}{\partial e_l} \big)
\end{split}
\end{align}
for all stable pairs $(g,n)$. Let $Z^s_{\mathrm{anc}}$ denote the total ancestral potential potential and $\res$ the restriction to the insertions used in~\eqref{eq:g-n-function}. For $s'=s\mathbb{g}^{-1}$, use the two adapted frames lifting the same graded basis. By the argument of Chang--Guo--Li~\cite[Lemmas~6.7--6.9]{CGL}, the corrected restriction intertwines Givental quantization~\cite{CTEffective,ST} with geometric quantization.
\begin{equation}\label{diag:gq-discrepancy}
\minCDarrowwidth=6em
\begin{CD}
 Z^s_{\mathrm{anc}} @>{\widehat{\mathbb{g}(u)}}>> Z^{s'}_{\mathrm{anc}}\\
 @V{(1-e_0)\cdot\res}VV @VV{(1-e_0)\cdot\res}V\\
 \Psi^s @>{\widehat{\mathbb{g}(1)}}>> \Psi^{s'} .
\end{CD}
\end{equation}
Take $s=s^{\sf hol}$ holomorphic and $s'=s^{\sf BT}$, so that $\Psi^{s'}=\Psi$. By~\cite[Lemma~7.7 and Proposition~7.8]{ST}, the $\db$-derivative of $Z^{s^{\sf BT}}_{\mathrm{desc}}$ is given by the infinitesimal Givental action of $(\db\mathbb{g})\mathbb{g}^{-1}=-\overline C$. By~\eqref{diag:gq-discrepancy} and~\eqref{eq:fock-connection} we obtain
\begin{equation}\label{eq:restricted-ST-anomaly}
 \db_{\bar j}\Psi=-\widehat{\overline{C_j}}\Psi
 =\left(G_{i\bar j}e_i\partial_{e_0}
 +\frac{\hbar}{2}\overline C_{\bar j}^{kl}\partial_{e_k}\partial_{e_l}\right)\Psi.
\end{equation}
Divide by $\Psi$ and use $\partial_{e_0}\log(1-e_0)=-\sum_{m\geq0}e_0^m$. The terms of genus $g$ and fiber degree $n$ give precisely Equation~\eqref{eq:hae1}. 
\end{proof}

\begin{Proposition}\label{prop:hae2}
The equation $(\mathscr{D}^{\cF})^{(1,0)}\Psi= \alpha\cdot \Psi$ holds.
\end{Proposition}

\begin{proof}
We first verify the following identities, the first two for $2g-2+n>0$.
\begin{align}~\label{eq:hae2}
\begin{split}
\frac{\partial F_{g,n+1}}{\partial e_0} + D^{(1,0)}_{\lambda\partial_\lambda} F_{g,n}& =0,\\
\frac{\partial F_{g,n+1}}{\partial e_j} + D^{(1,0)}_{\partial_j+K_j\lambda \partial_\lambda} F_{g,n}- e_0 \frac{\partial F_{g,n}}{\partial e_j} &=0,\\
 \frac{\partial F_{0,3}}{\partial e_i} + \frac{1}{2} C_{i,j,k} e_j e_k &=0 .
\end{split}
\end{align}

Recall here $D$ is as defined in~\eqref{eq:gm-decomposition}. By the scaling property of CEI, we have $D^{(1,0)}_{\lambda\partial_\lambda} F_{g,n}=(2-2g-n)F_{g,n}$. Thus, the first equation follows from the dilaton equation~\cite[Theorem~3.5]{ST}.

For the second equation take $f_j$ as in~\eqref{eq:local-frame}. For $2g-2+n>0$ we compute
\begin{align*}
 (2g-2+n)D^{(1,0)}_{f_j}F_{g,n}
 &=D^{(1,0)}_{f_j}\partial_{e_0}F_{g,n+1}\\
 &=-\partial_{e_j}\partial_{e_0}F_{g,n+2}
   +\partial_{e_j}F_{g,n+1}
   +e_0\partial_{e_j}\partial_{e_0}F_{g,n+1}\\
 &=-(2g-1+n)\partial_{e_j}F_{g,n+1}
   +\partial_{e_j}F_{g,n+1}
   +(2g-2+n)e_0\partial_{e_j}F_{g,n}\\
 &=(2g-2+n)\bigl(-\partial_{e_j}F_{g,n+1}
   +e_0\partial_{e_j}F_{g,n}\bigr).
\end{align*}
The first equality inserts a distinguished dilaton by~\cite[Theorem~3.5]{ST}, or by~\cite[Eq.~(7.5)]{ST} if $n=0$. For the second equality we apply the divisor equation~\cite[Theorem~6.5]{ST}. The third equality is again by the dilaton equation. Cancelling $2g-2+n$ gives the second equation of~\eqref{eq:hae2}.

For the third equation, recall from~\cite{CTEffective} the genus-zero three-point function is given by the initial string vertex
\[
 \widehat{\cV}_{0,1,2}=\frac{1}{2}\;\;
 \begin{tikzpicture}[baseline={([yshift=-1.2ex]current bounding
      box.center)},scale=0.3] 
\draw [thick] (0,0) to (0,2);
\draw [thick] (-0.2, 1.8) to (0.2, 2.2);
\draw [thick] (0.2, 1.8) to (-0.2, 2.2);
\draw [thick] (0,0) to (-2,0);
\draw [thick] (0,0) to (2,0);
\draw [thick] (-2.2,0) circle [radius=0.2];
\draw [thick] (2.2,0) circle [radius=0.2];
\end{tikzpicture}.
\]
This operation is dual to the cup product on Hochschild cohomology under the identification $HH^*(X)\cong (HH_*(X)[3])^\vee$~\cite{AmoTu}. Under the comparison of Calaque--Rossi--Van den Bergh~\cite{CRV} and Ramadoss~\cite{Ram}, the Kodaira--Spencer action on the associated graded is $C_i$. Thus by the comparison in Equation~\eqref{eq:tu-pairing}, we have
\[
 \big\langle\KS(\partial_i)\lrcorner\Omega,\KS(\partial_j)\lrcorner\Omega,
 \KS(\partial_k)\lrcorner\Omega\big\rangle_0
 =-\sum_l C_{ij}^{\bar l}g_{k\bar l}=C_{ijk}.
\]
Since a genus-zero three-point function with a positive descendant vanishes, the three minus signs in~\eqref{eq:g-n-function} give
\[
 F_{0,3}=-\frac{1}{6}C_{ijk}e_i e_j e_k,\qquad
 \frac{\partial F_{0,3}}{\partial e_i}=-\frac{1}{2}C_{ijk}e_j e_k.
\]

Summing over stable pairs $(g,n)$ and using Equation~\eqref{eq:hae2}, we obtain
\begin{align*}
 \Psi^{-1}\mathscr D^\cF_{f_0}\Psi
 &=(\partial_{e_0}+D_{f_0})\log\Psi\\
 &=\sum_{g,n}\hbar^{g-1}\bigl(\partial_{e_0}F_{g,n+1}+D_{f_0}F_{g,n}\bigr)
    +\partial_{e_0}F_{1,1}-1\\
 &=\partial_{e_0}(F_{1,1}-e_0),\\[3pt]
 \Psi^{-1}\mathscr D^\cF_{f_i}\Psi
 &=\bigl((1-e_0)\partial_{e_i}+D_{f_i}\bigr)\log\Psi
    +\frac{1}{2\hbar}C_{ijk}e_je_k\\
 &=\sum_{g,n}\hbar^{g-1}\bigl(\partial_{e_i}F_{g,n+1}
    +D_{f_i}F_{g,n}-e_0\partial_{e_i}F_{g,n}\bigr)\\
 &\quad+\frac{1}{\hbar}\bigl(\partial_{e_i}F_{0,3}+\tfrac12 C_{ijk}e_je_k\bigr)
    +\partial_{e_i}F_{1,1}\\
 &=\partial_{e_i}(F_{1,1}-e_0).
\end{align*}
Putting together yields 
\begin{align*}
 (\mathscr D^\cF)^{(1,0)}\Psi
 &=\delta^{(1,0)}(F_{1,1}-e_0)\cdot\Psi
\end{align*}
as we desired to prove. 
\end{proof}

\section{Deformation quantization}\label{sec:deformation-quantization}

In this section we use local flat holomorphic splittings of the Hodge filtration to construct a quantization of $\widetilde M$ in the sense of Kontsevich and Soibelman.

\subsection{The framework of Kontsevich and Soibelman}\label{subsec:ks-framework}

Recall from Subsection~\ref{subsec:special-kahler} that the pullback $\pi^*\bbH$ along $\pi:\widetilde M\to M$ is a symplectic vector bundle with intersection form $\pi^*Q$ and flat symplectic connection $\widetilde\nabla$. We have the isomorphism~\eqref{eq:iso-freed}
\[   \widetilde{\nabla} \Omega: T_{\widetilde{M}} \longrightarrow \pi^*F^2\bbH.
\]
Let us post-compose this map with the inclusion $\pi^*F^2\bbH \hookrightarrow \pi^*\bbH$, which yields a map denoted by
\begin{equation}\label{eq:iota}
 \iota: T_{\widetilde{M}} \hookrightarrow \pi^*\bbH,\qquad
 \iota(v)=\widetilde\nabla_v\Omega.
\end{equation}
The image of $\iota$ is the Lagrangian subbundle $\pi^*F^2\bbH$.
\begin{Lemma}\label{lem:torsion-free}
The connection $\widetilde{\nabla}$ is torsion-free with respect to $\iota$, i.e. we have
\[ \iota([X,Y])= \widetilde{\nabla}_X \iota(Y) - \widetilde{\nabla}_Y \iota(X).\]
\end{Lemma}

\begin{proof}
By definition of $\iota$, the torsion-free property is equivalent to
\[ \widetilde{\nabla}_{[X,Y]} \Omega = \widetilde{\nabla}_X \widetilde{\nabla}_Y \Omega - \widetilde{\nabla}_Y \widetilde{\nabla}_X \Omega,\]
which is just the flatness of $\widetilde{\nabla}$.
\end{proof}

This is the framework of affine symplectic connections of Kontsevich and Soibelman~\cite[Section~7.3]{KonSoi}. They regard $\iota$ as a $\pi^*\bbH$-valued one-form on $\widetilde M$. The torsion-free condition of Lemma~\ref{lem:torsion-free} is precisely the equation $d^{\widetilde\nabla}\iota=0$.

We recall the Lagrangian germ $L_x\subset\bbH_x$ associated to a point $x\in\widetilde M$~\cite[Section~5.1]{KonSoi}. The affine symplectic connection $\widetilde\nabla+\iota$ defines local parallel transport maps
\[ T_{y,x}: \bbH_y \ra \bbH_x.\]
The germ $L_x$ is the image of $y\mapsto T_{y,x}(0)$ for $y$ near $x$. In a Gauss--Manin trivialization the flatness equation is
\[ \widetilde{\nabla}_v A + \iota(v) = \widetilde{\nabla}_v (A+\Omega)=0.\]
The initial condition $A(y)=0$ gives $A=-\Omega+\Omega_y$. Hence $T_{y,x}(0)=\Omega_y-\Omega_x$ and
\begin{equation}\label{eq:lag-germ}
L_x:=\{ \Omega_y - \Omega_x \mid y\in N\} .\end{equation}
Here $N$ is a simply connected neighborhood of $x$ on which the trivialization is defined. The map $y\mapsto\Omega_y-\Omega_x$ is the Calabi--Yau period map translated to the origin.

From the Kontsevich--Soibelman framework $\big( \widetilde{M}, \pi^*\bbH, \pi^*Q, \widetilde{\nabla}, \iota\big)$ we form the bundle of Weyl algebras completed at the origin
\[
 \mathbb{W}:=
 \widehat T_{\cO_{\widetilde M}}(\pi^*\bbH)[[\hbar]]/
 {\big\langle \alpha\otimes\beta-\beta\otimes\alpha
 +\hbar\,(\pi^*Q)(\alpha,\beta)\big\rangle}.
\]
Here $\widehat T$ denotes the completed tensor algebra, and the brackets denote the closed two-sided ideal generated by the displayed elements as $\alpha,\beta$ range over local sections of $\pi^*\bbH$.
Since the connection $\widetilde{\nabla}$ preserves the symplectic form $\pi^*Q$, it induces a connection on $\mathbb{W}$. Furthermore, we may use $\iota$ to define Fedosov's Koszul operator $\delta$ (compare with Equation~\eqref{eq:koszul-operator} in the $C^\infty$ case) by setting
\[ \delta_X (\alpha):= Q(\iota(X),\alpha), \;\; X\in T_{\widetilde{M}}, \;\alpha\in \pi^*\bbH,\]
and extending it to $\mathbb{W}$ as a derivation. This yields a connection $\mathscr{D}^{\mathbb{W}}:= \widetilde{\nabla}- \delta$ on $\mathbb{W}$. Lemma~\ref{lem:torsion-free} implies that this connection is flat. Recall the following from~\cite[Definition 7.3.1]{KonSoi}.

\begin{Definition}\label{def:ks-framework}
A quantization of the tuple $\big( \widetilde{M}, \pi^*\bbH, \pi^*Q, \widetilde{\nabla}, \iota\big)$ is given by a collection of closed left ideals
\[ \{ J_x \subset \mathbb{W}_x \}_{x\in \widetilde{M}},\]
such that 
\begin{itemize}
\item[(a.)] the left ideal $J\subset \mathbb{W}$ is preserved by the connection $\mathscr{D}^{\mathbb{W}}$;
\item[(b.)] the cyclic module $\mathbb{W}_x/J_x$ is a quantization of the Lagrangian germ $L_x \subset \bbH_x$ defined in Equation~\eqref{eq:lag-germ}.
\end{itemize}
\end{Definition}

\subsection{Construction of the quantization}\label{subsec:construction-quantization}

Let $x\in \widetilde{M}$ be a point in the moduli space corresponding to a smooth projective Calabi--Yau $3$-fold $(X,\Omega)$ with a nowhere-vanishing volume form on it. We may choose a splitting $s$ of its Hodge filtration. In particular, we obtain a Lagrangian complement to the Lagrangian inclusion $\iota: T_{\widetilde{M},x} \ra \bbH_x= H^3(X,\mathbb{C})$, which induces an isomorphism of symplectic vector spaces
\[ \phi^s: \big( T_{\widetilde{M},x}\oplus  T_{\widetilde{M},x}^\vee, \omega_0\big) \ra \bbH_x,\]
where $\omega_0$ is the canonical symplectic form on the direct sum of a vector space and its dual, and $\bbH_x$ is endowed with the intersection pairing. On the cotangent summand the sign is fixed by $Q(\phi^s(\eta),\iota(v))=\eta(v)$. The map $\phi^s$ induces an isomorphism of the corresponding Weyl algebras
\begin{equation}\label{eq:weyl-isomorphism}
 \Phi^s: \mathbb{W}\big( T_{\widetilde{M},x}\oplus  T_{\widetilde{M},x}^\vee, \omega_0\big) \ra \mathbb{W}_x=\mathbb{W}(\bbH_x).
\end{equation}
Choose an adapted basis $f_0,\ldots,f_\mu$ of $T_{\widetilde M,x}$ with $\iota(f_0)=\Omega$ and $\iota(f_i)$ the $s$-lift of $\KS(f_i)\lrcorner\Omega$ for $i>0$. Write $e_0,\ldots,e_\mu$ for its dual basis. For each pair $(g,n)$ such that $2g-2+n>0$, we define the generating function of categorical enumerative invariants by
\[F^{X,\Omega,s}_{g,n}:= \sum_{k_0+k_1+\cdots+k_\mu=n} \langle (\Omega\psi)^{k_0}, (-\KS(f_1)\lrcorner\Omega)^{k_1},\ldots,(-\KS(f_\mu)\lrcorner\Omega)^{k_\mu}\rangle^s_g \prod_{j=0}^\mu \frac{e_j^{k_j}}{k_j!}.\]
We then set the total potential as
\begin{equation}\label{eq:Psi-s}
 \Psi^{X,\Omega,s}:= \exp\big(\sum_{g,n} F^{X,\Omega,s}_{g,n}  \cdot \hbar^{g-1} + \log(1-e_0)\big).
 \end{equation}
These definitions generalize Equations~\eqref{eq:g-n-function} and~\eqref{eq:Psi} with an arbitrary splitting data $s$.  The Weyl algebra $\mathbb{W}_x$ acts on it via the standard Fock representation. We define the left ideal $J_x\subset \mathbb{W}_x$ by 
\begin{equation}\label{eq:ideal-J} J_x:= \Phi^s \big( {\sf Ann}(\Psi^s) \big),\end{equation}
where ${\sf Ann}(\Psi^s)$ is the annihilator of $\Psi^s$ by the standard action of the Weyl algebra on the Fock module. 

\begin{Lemma}\label{lem:splitting-ideal}
For any two splittings $s,s'$ of the Hodge filtration of $(X,\Omega)$,
\[
 \Phi^{s'}\bigl({\sf Ann}(\Psi^{s'})\bigr)
       =\Phi^s\bigl({\sf Ann}(\Psi^s)\bigr)\ \subset\ \mathbb W_x .
\]
In particular, the left ideal $J_x$ in~\eqref{eq:ideal-J} is intrinsic to $(X,\Omega)$.
\end{Lemma}

\begin{proof}
Write $s'=s\mathbb{g}^{-1}$. The Weyl bundle automorphism $(\Phi^{s'})^{-1}\Phi^s$ is induced by $\mathbb{g}(1)$. By diagram~\eqref{diag:gq-discrepancy}, its quantization carries $\Psi^s$ to $\Psi^{s'}$. Taking annihilators gives the desired equality.
\end{proof}

Lemma~\ref{lem:splitting-ideal} compares splittings at a fixed point $x$. To obtain a quantization in the sense of Definition~\ref{def:ks-framework} one must also control the variation of $J_x$ with $x$. For this purpose we use splittings in families. Furthermore, we shall need a kind of flatness of splitting with respect to the Gauss-Manin connection. More precisely, let us consider a splitting $s$ defined on an open subset $V\subset \widetilde{M}$. By Lemma~\ref{lem:equiv-splitting}, the splitting is equivalent to an isomorphism
\begin{equation}\label{eq:sympl-iso-bundle} 
\varphi^s: \bigoplus_{p=0}^{3} \pi^*\bbH^{p,3-p}|_V\cong (\pi^*\bbH)|_V,
\end{equation}
compatible with the natural filtrations on both sides. We call $s$ a {\sl flat splitting} over $V$ if the pullback connection $(\varphi^s)^*\widetilde{\nabla}$ has the form
\begin{equation}\label{eq:flat-splitting-connection-form} \widetilde{\nabla}^s = \begin{bmatrix}
    D^s & 0 & 0 & 0\\
    C^s & D^s & 0 & 0\\
    0 & C^s & D^s & 0\\
    0 & 0 & C^s & D^s
\end{bmatrix}\end{equation}
in the direct decomposition of the Hodge bundle. Note that the lower triangular part $C^s$ is forced upon us by Griffiths' transversality. 

\begin{Lemma}\label{lem:flat-s}
    Flat splittings exist locally in the analytic topology of $\widetilde{M}$.
\end{Lemma}

\begin{proof}
Let $x=(X,\Omega)\in\widetilde M$. We follow Liu~\cite[Sections~3.5--3.6]{Liu}, allowing cycles with complex coefficients. By a choice of $A$- and $B$-cycles we mean a symplectic basis $(A^0,\ldots,A^\mu,B_0,\ldots,B_\mu)$ of $H_3(X,\C)$ for the intersection pairing, so that
\[
 \langle A^i,A^j\rangle=\langle B_i,B_j\rangle=0,\qquad
 \langle A^i,B_j\rangle=\delta^i_j.
\]
To the $A$-cycles we associate the Lagrangian subspace
\[
 L_A:=\left\{\alpha\in H^3(X,\C)\ \middle|\ \int_{A^i}\alpha=0
       \text{ for }0\leq i\leq\mu\right\}.
\]
The Poincar\'e duals of the $A^i$ span $L_A$. Since any basis of a Lagrangian subspace extends to a symplectic basis, we may choose the cycles so that $L_A$ is complementary to $F^2$. The $A$-periods then give coordinates on $F^2$, and we may number the cycles so that $\int_{A^0}\Omega\neq 0$.

Extend the cycles by parallel transport over a simply connected neighborhood $V$ of $x$. After shrinking $V$, both conditions persist. We thus obtain a splitting $(T,L_A)$ with
\[
 T:=\left\{\alpha\in F^2\ \middle|\ \int_{A^0}\alpha=0\right\},
 \qquad F^2=F^3\oplus T.
\]

By Lemma~\ref{lem:equiv-splitting}, this yields a direct sum decomposition:
\[ H^3(X, \mathbb{C}) \cong  F^3 \oplus T \oplus U_2 \oplus U_1 \]
where $U_2$ and $U_1$ are subspaces of $L_A$ orthogonal to $F^3$ and $T$ respectively.

Over $V$ we obtain the corresponding decomposition of bundles
\[  \pi^*F^3\bbH|_V \oplus \mathbb{T} \oplus \mathbb{U}_2 \oplus \mathbb{U}_1 \cong \pi^*\bbH|_V. \]
By~\eqref{eq:iso-freed}, the $A$-periods $x^i=\int_{A^i}\Omega$ are local homogeneous coordinates on $\widetilde M$. We use $(x^0,t_1,\ldots,t_\mu)$ with $t_j=x^j/x^0$ and write $\widetilde\nabla_j$ for differentiation along $\partial/\partial t_j$. Let us set
\[ h_0 := \frac{\Omega}{x^0},\quad\quad h_j := \widetilde{\nabla}_j h_0,\] 
along with the dual elements $h^j\in\mathbb U_2$ and $h^0\in\mathbb U_1$, normalized by $Q(h_a,h^b)=\delta_a^b$. In this frame the connection of $\widetilde{\nabla}_i$ is
\[  \begin{pmatrix} 
0 & 0 & 0 & 0 \\ 
\mathbb{I}_i & 0 & 0 & 0 \\ 
0 & C_i & 0 & 0 \\ 
0 & 0 & -\mathbb{I}_i^T & 0 
\end{pmatrix} \]
where:
\begin{enumerate}
    \item $\mathbb{I}_i$ is a $\mu \times 1$ column vector with a $1$ in the $i$-th row and $0$ elsewhere, representing $\widetilde{\nabla}_i h_0=h_i$.
    \item $C_i$ is the symmetric period matrix with entries $(C_i)_{jk}=Q(h_k,\widetilde\nabla_i h_j)$. The order in $Q$ extracts the coefficient of $h^k$ in $\widetilde\nabla_i h_j$.
    \item $-\mathbb{I}_i^T$ is the transpose block dictated by symplectic metric compatibility.
\end{enumerate}
Indeed, the $A$-periods of $h_0$ are $(1,t_1,\ldots,t_\mu)$ and those of $h_j$ are constant. Hence $\widetilde\nabla_i h_j\in L_A\cap F^1=\mathbb U_2$, by Griffiths' transversality. Since $L_A$ is flat, differentiation of the duality relations gives $\widetilde\nabla_i h^j=-\delta_i^j h^0$ and $\widetilde\nabla_i h^0=0$.  These identities give all the blocks required in~\eqref{eq:flat-splitting-connection-form}.
\end{proof}

Let $s=(T,L)$ be a flat holomorphic splitting over $V$. We use the map $\iota$ of~\eqref{eq:iota} to identify $T_V$ with $F=\pi^*F^2\bbH|_V$. Denote by $D^L$ the connection on $T_V$ obtained by projecting $\widetilde\nabla$ to $F$ along $L$. Since $F$ is Lagrangian, Lemma~\ref{lem:torsion-free} implies that the cubic form
\[
 C(u,v,w):=Q(\iota u,\widetilde\nabla_v(\iota w))
\]
is symmetric. In the frame $(f_0,\ldots,f_\mu)$ used in~\eqref{eq:Psi-s}, denote by $C_{abc}:=C(f_a,f_b,f_c)$.

Since $L$ is also flat, for $w\in T_V$ and $\lambda\in\Omega^1_V$ we have
\[
 (\phi^s)^{-1}\widetilde\nabla_v\bigl(\phi^s(w,\lambda)\bigr)
   =\bigl(D^L_v w,D^L_v\lambda-C(v,w,\cdot)\bigr).
\]
Applying the geometric quantization rule~\eqref{eq:quantization-operator} as in~\eqref{eq:fock-connection}, we obtain the Fock connection
\[
 \mathscr D^{\bbF,s}_{f_a}
 =D^L_{f_a}+\partial_{e_a}
    +\frac{1}{2\hbar}\sum_{b,c}C_{abc}e_be_c .
\]
Here $\rho_s$ denotes the Fock action of $\mathbb W$ through $(\Phi^s)^{-1}$, with $\Phi^s$ as in~\eqref{eq:weyl-isomorphism}.

\begin{Lemma}\label{lem:flat-scalar}
Let $s$ be a flat holomorphic splitting over $V$.
\begin{enumerate}
\item\label{item:flat-commutator} For a holomorphic vector field $v$ on $V$ and a local section $w$ of $\mathbb W$, we have
\[
 [\mathscr D^{\bbF,s}_v,\rho_s(w)]=\rho_s(\mathscr D^{\mathbb W}_v w).
\]
\item\label{item:flat-state} The CEI potential~\eqref{eq:Psi-s} satisfies
\begin{equation}\label{eq:flat-scalar}
 \mathscr D^{\bbF,s}\Psi^s=\alpha^s\Psi^s,\qquad
 \alpha^s(f_a)=\partial_{e_a}(F^s_{1,1}-e_0).
\end{equation}
\end{enumerate}
\end{Lemma}
\begin{proof}
For~(\ref{item:flat-commutator}), it suffices to check the identity on the Weyl generators. This follows by taking commutators with $e_b$ and $\hbar\partial_{e_b}$.

For~(\ref{item:flat-state}), we argue as in the proof of Proposition~\ref{prop:hae2}. By~\eqref{eq:flat-splitting-connection-form}, $s$ is admissible in the sense of~\cite[Eq.~(6.12)]{ST}. The dilaton and divisor equations~\cite[Theorems~3.5 and~6.5, Eq.~(7.5)]{ST} give
\[
 D^L_{f_a}F^s_{g,n}=-\partial_{e_a}F^s_{g,n+1},\qquad 2g-2+n>0.
\]
Summing over stable pairs gives
\begin{align*}
 (\Psi^s)^{-1}\mathscr D^{\bbF,s}_{f_a}\Psi^s
 &=\frac{1}{\hbar}\left(\partial_{e_a}F^s_{0,3}
       +\frac12\sum_{b,c}C_{abc}e_be_c\right)\\
 &\quad+\partial_{e_a}F^s_{1,1}
       +(D^L_{f_a}+\partial_{e_a})\log(1-e_0)\\
 &=\partial_{e_a}F^s_{1,1}-\delta_a^0 .
\end{align*}
\end{proof}

\begin{Theorem}\label{thm-main-2}
The ideals $J_x$ of~\eqref{eq:ideal-J} form a holomorphic left ideal $J\subset\mathbb W$ on $\widetilde M$ satisfying
\[
 \mathscr D^{\mathbb W}J\ \subset\ \Omega^1_{\widetilde M}\otimes J .
\]
The cyclic quotient $\mathbb W_x/J_x$ quantizes the period germ $L_x$ at each $x$. Thus $J$ is a quantization in the sense of Definition~\ref{def:ks-framework}.
\end{Theorem}

\begin{proof}
First work in a flat holomorphic splitting $s$ provided by Lemma~\ref{lem:flat-s}. The family CEI in this splitting are holomorphic~\cite[Section~7.1]{ST}. Set $W^s=\hbar\log\Psi^s$. Its coefficients are holomorphic formal power series in $e$ and $\hbar$, since the genus-zero pole is simple. Let $p_a$ denote the Weyl generator corresponding to $\iota(f_a)$, acting by $\hbar\partial_{e_a}$. In these coordinates the completed annihilator is generated as a left ideal by
\begin{equation}\label{eq:ann-family-generators}
 P_a^s=p_a-\partial_{e_a}W^s,\qquad 0\le a\le\mu .
\end{equation}
Indeed the $P_a^s$ commute and satisfy $[P_a^s,e_b]=\hbar\delta_{ab}$. The change of generators is continuous since $\partial_{e_a}W^s$ has total degree at least two by stability. Normal ordering in the $P_a^s$ therefore leaves a unique remainder in the multiplication variables. Acting on $\Psi^s$ gives this remainder times $\Psi^s$, so the remainder vanishes exactly on the annihilator. This description works over the chart and commutes with evaluation at $x$. By Lemma~\ref{lem:splitting-ideal} the ideals on two charts have identical fibers. The holomorphic normal-order remainder is therefore zero on one chart wherever the section belongs to the ideal on the other. The local ideals glue to $J$.

For a local section $w$ of $J$ and a holomorphic vector field $v$, applying parts~(\ref{item:flat-commutator}) and~(\ref{item:flat-state}) of Lemma~\ref{lem:flat-scalar} in turn gives
\begin{align*}
 0=\mathscr D^{\bbF,s}_v\bigl(\rho_s(w)\Psi^s\bigr)
 &=\rho_s(\mathscr D^{\mathbb W}_v w)\Psi^s
    +\rho_s(w)\mathscr D^{\bbF,s}_v\Psi^s\\
 &=\rho_s(\mathscr D^{\mathbb W}_v w)\Psi^s,
\end{align*}
since $\alpha^s(v)$ is a function on the base. Hence $\mathscr D^{\mathbb W}_v w\in J$.

By~\eqref{eq:ann-family-generators} the quotient at $x$ is free of rank one over the multiplication subalgebra $\mathbb C[[e_0,\ldots,e_\mu,\hbar]]$ and is flat over $\mathbb C[[\hbar]]$. Its classical support is the graph $p_a=\partial_{e_a}W^s_0$, where $W^s_0=W^s\bmod\hbar$. By genus-zero stability $W^s_0$ has no terms of degree less than three, so the graph contains the origin at every point.

To identify the graph, regard the symbol of $h\in\bbH_x$ as the function $\xi\mapsto Q(\xi,h)$. Differentiation along $\widetilde\nabla_v\xi=-\iota(v)$ gives $Q(\xi,\widetilde\nabla_v h)-Q(\iota(v),h)$, the classical Weyl connection on this symbol. In a flat trivialization, affine transport takes the origin at $y$ to $\Omega_y-\Omega_x$ at $x$. Since this difference vanishes along $y=x$, substitution is defined in the completion along the diagonal. Since $\mathscr D^{\mathbb W}$ preserves $J$, Taylor transport preserves the graph ideal modulo $\hbar$. Thus $\Omega_y-\Omega_x$ lies on the graph at $x$. The differential of its $e_a$-coordinate at $y=x$ is $Q(\iota(-),\phi^s(e_a))=-e_a$. The formal inverse function theorem identifies this period germ with the entire graph. This proves the second assertion.
\end{proof}

\subsection{Relation with deformation quantization}\label{subsec:relation-deformation-quantization}

Theorem~\ref{thm-main-2} gives the following bundles with flat connection on $\widetilde M$.
\begin{enumerate}
    \item a bundle of algebras with a flat connection $\big( \mathbb{W}, \mathscr{D}^\mathbb{W}\big)$;
    \item a bundle of $\mathbb{W}$-modules with a flat connection $\big( \mathbb{W}/J, \mathscr{D}^{\mathbb{W}/J}\big)$.
\end{enumerate}
From these bundles with flat connections, we can form their associated de Rham complexes:
\begin{enumerate}
    \item for $\big( \mathbb{W}, \mathscr{D}^\mathbb{W}\big)$, we get
    \[\Omega_{\widetilde{M}}^\bullet(\mathbb{W}):= \mathbb{W} \stackrel{\mathscr{D}^{\mathbb{W}}}{\longrightarrow} \mathbb{W}\otimes \Omega_{\widetilde{M}}^1 \stackrel{\mathscr{D}^{\mathbb{W}}}{\longrightarrow} \mathbb{W}\otimes \Omega_{\widetilde{M}}^2 \stackrel{\mathscr{D}^{\mathbb{W}}}{\longrightarrow} \cdots.   \]
    \item for $\big( \mathbb{W}/J, \mathscr{D}^{\mathbb{W}/J}\big)$, we get
    \[\Omega_{\widetilde{M}}^\bullet(\mathbb{W}/J):=\mathbb{W} /J\stackrel{\mathscr{D}^{\mathbb{W}/J}}{\longrightarrow} (\mathbb{W}/J)\otimes \Omega_{\widetilde{M}}^1 \stackrel{\mathscr{D}^{\mathbb{W}/J}}{\longrightarrow} (\mathbb{W}/J)\otimes \Omega_{\widetilde{M}}^2 \stackrel{\mathscr{D}^{\mathbb{W}/J}}{\longrightarrow} \cdots.   \]
\end{enumerate}
Write $\mathcal A=\ker(\mathscr D^{\mathbb W})$ and $\mathcal M=\ker(\mathscr D^{\mathbb W/J})$. We first describe these two sheaves in a flat splitting $s=(T,L_s)$ over $V$, as supplied by Lemma~\ref{lem:flat-s}. Choose a flat basis $(e_0,\ldots,e_\mu)$ of $L_s$. The periods $x^a=Q(e_a,\Omega)$ are local coordinates. Under $\phi^s$ we identify $dx^a$ with $e_a$, since $dx^a(v)=Q(e_a,\iota v)$. In this frame write $\partial_a=\partial/\partial x^a$ and $C_{abc}=C(\partial_a,\partial_b,\partial_c)$.

\begin{Lemma}\label{lem:period-fock}
In the period coordinates the Fock connection is given by
\begin{equation}\label{eq:conn-fock-splitting}
 \mathscr D^{\bbF,s}_a
 =\partial_a+\partial_{e_a}
       +\frac{1}{2\hbar}\sum_{b,c} C_{abc} e_b e_c .
\end{equation}
It is flat and $d\alpha^s=0$.
\end{Lemma}
\begin{proof}
The $dx^a$ are parallel for $D^{L_s}$, giving~\eqref{eq:conn-fock-splitting}. Since $\widetilde\nabla_a\iota(\partial_b)=-\sum_c C_{abc}e_c$, flatness of $\widetilde\nabla$ gives $\partial_a C_{bcd}=\partial_b C_{acd}$. Together with the symmetry of $C$, this shows that the operators in~\eqref{eq:conn-fock-splitting} commute. Applying their commutator to $\Psi^s$ gives $d\alpha^s=0$ by~\eqref{eq:flat-scalar}.
\end{proof}

For a Gauss--Manin flat section $h$ of $\pi^*\bbH$ put
\begin{equation}\label{eq:horizontal-period}
 H_h=h+Q(\Omega,h)\cdot 1 .
\end{equation}
Since $\iota=\widetilde\nabla\Omega$, we have $\mathscr D^{\mathbb W}H_h=0$. The elements $-H_{e_a}=x^a-e_a$ commute. For a holomorphic function $f$ in these coordinates, write $\sigma_s(f)=f(x-e)$ for its formal Taylor series
\[
 \sigma_s(f)=f(-H_{e_0},\ldots,-H_{e_\mu})
 =\sum_{k=0}^{\infty}\frac{(-1)^k}{k!}\!
   \sum_{a_1,\ldots,a_k=0}^{\mu}
   \frac{\partial^k f}{\partial x^{a_1}\cdots\partial x^{a_k}}(x)\,
   e_{a_1}\cdots e_{a_k}.
\]
Observe the leading term is simply $f(x)$ itself. This is the standard Taylor map to horizontal sections of the jet bundle~\cite[Section~2]{CFT}~\cite[Theorem~3.3]{Fed}. A change of flat basis transforms $x$ and $e$ by the same constant matrix, so the chain rule leaves the series unchanged. Using the local flat splitting $s$, we may give an explicit description of the $\mathcal{W}$-module structure on $\mathcal{W}/J$ over $V$. 

\begin{Lemma}\label{lem:cyclic-fock}
Let $s$ be a flat holomorphic splitting over $V$ and let $\bbF_s=\mathcal O_V[[e,\hbar]]\Psi^s$ be the cyclic Fock bundle. There is a canonical isomorphism of $\mathbb W|_V$-modules with flat connection
\[
 \bigl((\mathbb W/J)|_V,\mathscr D^{\mathbb W/J}\bigr)
 \xrightarrow{\ \sim\ }
 \bigl(\bbF_s,\mathscr D^{\bbF,s}-\alpha^s\bigr),
 \qquad [w]\longmapsto\rho_s(w)\Psi^s .
\]
\end{Lemma}
\begin{proof}
The $\mathbb W|_V$-linear map $w\mapsto\rho_s(w)\Psi^s$ has kernel $J|_V$ by~\eqref{eq:ideal-J} and image $\bbF_s$ by normal ordering with respect to~\eqref{eq:ann-family-generators}. By Lemma~\ref{lem:flat-scalar},
\[
 (\mathscr D^{\bbF,s}_v-\alpha^s(v))\bigl(\rho_s(w)\Psi^s\bigr)
 =\rho_s(\mathscr D^{\mathbb W}_v w)\Psi^s,
\]
which proves compatibility with the connections.
\end{proof}

\begin{Lemma}\label{lem:horizontal-chart}
The two de Rham complexes have the following cohomology sheaves on $V$.
\begin{enumerate}
\item $\mathcal H^0(\Omega_V^\bullet(\mathbb W))=\mathcal A|_V$ and $\mathcal H^k(\Omega_V^\bullet(\mathbb W))=0$ for $k>0$.
\item $\mathcal H^0(\Omega_V^\bullet(\bbF_s))\cong\mathcal M|_V\cong\mathcal O_V[[\hbar]]$ and $\mathcal H^k(\Omega_V^\bullet(\bbF_s))=0$ for $k>0$.
\end{enumerate}
The Weyl action on $\mathcal M|_{V}$ realizes $\mathcal A|_V$ as the local Rees algebra of differential operators.
\end{Lemma}
\begin{proof}
Complete the $e_a$ to a flat symplectic frame with $Q(e_a,u_b)=\delta^a_b$. The horizontal generators $P_a=\sigma_s(Q(\Omega,u_a))-H_{u_a}$ commute by isotropy of the period map. With the $P_a$ ordered on the right, the differential on each coefficient is $\sum_a dx^a(\partial_a+\partial_{e_a})$. By~\eqref{eq:flat-scalar} and~\eqref{eq:conn-fock-splitting} it acts in the same way on the coefficient of $\Psi^s$. Both assertions follow from the formal Poincar\'e lemma~\cite[Section~2 and Lemma~4.7]{CFT}. By Lemma~\ref{lem:cyclic-fock}, the identification in~(2) is $f\mapsto\sigma_s(f)[1]\mapsto\sigma_s(f)\Psi^s$.
\end{proof}

For flat splittings $s_i$ over $V_i$, Section~\ref{subsec:construction-quantization} gives symplectic isomorphisms
\[
 \phi^{s_i}\colon (T_{\widetilde M}\oplus\Omega^1_{\widetilde M},\omega_0)
 \xrightarrow{\ \sim\ }(\pi^*\bbH,Q)
\]
with $\omega_0$ the canonical symplectic form. Each $\phi^{s_i}$ restricts to $\iota$ on $T_{\widetilde M}$. Thus on $V_{ij}$,
\[
 (\phi^{s_j})^{-1}\phi^{s_i}
 =\begin{pmatrix}1&-B_{ij}\\0&1\end{pmatrix},
 \qquad B_{ij}\in\Gamma(V_{ij},\operatorname{Sym}^2 T_{\widetilde M}).
\]
The $\End(T_{\widetilde M})$-valued one-form $B_{ij}\circ C$ sends $u$ to $w\mapsto B_{ij}(C(u,w,\cdot))$.

\begin{Proposition}\label{prop:genus-one-descent}
The one-forms $\alpha^{s_i}$ of~\eqref{eq:flat-scalar} are closed. Let $\eta_i=dx_i^0\wedge\cdots\wedge dx_i^\mu$ be the volume form in the homogeneous period coordinates of $s_i$. On $V_{ij}$ one has the equality of holomorphic one-forms
\begin{equation}\label{eq:genus-one-overlap}
 2(\alpha^{s_j}-\alpha^{s_i})
 =\operatorname{tr}(B_{ij}\circ C)
 =d\log(\eta_j/\eta_i).
\end{equation}
In the frame $\eta_i$, the flat holomorphic connection on $K_{\widetilde M}$ defined by the genus-one CEI is
\[
 \nabla^{\mathrm{BCOV}}\eta_i=2\alpha^{s_i}\otimes\eta_i.
\]
In particular $c_1(K_{\widetilde M})$ vanishes in de Rham cohomology. For a smooth projective family $p$, the canonical class is torsion in $\operatorname{Pic}(\widetilde M)$, that is, $K_{\widetilde M}^{\otimes N}\cong\mathcal O_{\widetilde M}$ for some $N>0$.
\end{Proposition}
\begin{proof}
Closedness follows from Lemma~\ref{lem:period-fock}. For the difference of the one-forms, use the same tangent frame on both sides of the overlap. By the proof of Lemma~\ref{lem:splitting-ideal}, we have
\[
 U_{ij}\Psi^{s_i}=\Psi^{s_j},\qquad U_{ij}=\exp\!\left(-\frac{\hbar}{2}\sum_{a,b}B_{ij}^{ab}
                         \partial_{e_a}\partial_{e_b}\right).
\]
The genus-one term linear in $e$ in $\log\Psi^s$ gives $\alpha^s$ by~\eqref{eq:flat-scalar}. Its change is a single contraction of the genus-zero cubic. Indeed a connected stable graph of genus one with one marking has at most one edge. The contribution with one edge is a trivalent genus-zero vertex with a self-loop. The degree-three term of $W^s_0$ is $-\sum C_{abc}e_ae_be_c/6$. To see its sign directly, evaluate the symbol $p_c$ on $\Omega_y-\Omega_x$. In period coordinates $x=(x^a)$ and $y=(y^a)$, its quadratic term is $-\sum_{a,b} C_{abc}(y^a-x^a)(y^b-x^b)/2$, and $e_a=x^a-y^a$ on the graph of Theorem~\ref{thm-main-2}. Applying $-\sum B_{ij}^{ab}\partial_{e_a}\partial_{e_b}/2$ to this cubic gives the first equality of~\eqref{eq:genus-one-overlap}. The contraction in~\eqref{eq:genus-one-overlap} also appears in the work of Coates--Iritani~\cite[Definition~4.51]{CoaIriFock}.

Comparing the two expressions for $\widetilde\nabla$ in the splittings $s_i,s_j$ gives $D^{L_{s_j}}-D^{L_{s_i}}=B_{ij}\circ C$. On $K_{\widetilde M}$ the induced connections therefore differ by $-\operatorname{tr}(B_{ij}\circ C)$. Since $D^{L_{s_i}}\eta_i=D^{L_{s_j}}\eta_j=0$, applying this difference to $\eta_j=(\eta_j/\eta_i)\eta_i$ gives the second equality in~\eqref{eq:genus-one-overlap}. Thus the local formulas for $\nabla^{\mathrm{BCOV}}$ agree on overlaps. Its curvature is $2d\alpha^{s_i}=0$, which gives the de Rham vanishing by Chern--Weil theory, which implies that the integral first Chern class is torsion.
\end{proof}

\noindent\emph{Remark.} For the interpretation of the genus-one quantization as a flat connection on the canonical bundle, see Kontsevich and Soibelman~\cite[Remark~7.3.8]{KonSoi}. For the torsion property of $K_{\widetilde M}$ in the Picard group, it may alternatively be derived from Eriksson-Freixas i Montplet's work~\cite{EFDRR}. Indeed, let $\lambda_{\mathrm{BCOV}}$ denote the BCOV line of $p$ as in~\cite[Section~1.6.4]{EFDRR}. Explicitly, this is given by $\lambda_{\mathrm{BCOV}}=\bigotimes_{a,b}(\det R^b p_*\Omega^a_{\mathfrak X/M})^{(-1)^{a+b}a}$. Expanding and pairing dual Hodge bundles by Serre duality gives
\[
 \pi^*\lambda_{\mathrm{BCOV}}\cong K_{\widetilde M}\otimes \pi^*(\det R^1p_*\Omega^1_{\mathfrak X/M})^{-1}.
\]
Furthermore, a relative polarization induces a perfect pairing on $R^1p_*\Omega^1_{\mathfrak X/M}$ by hard Lefschetz, so its determinant has trivial square. Now, by the BCOV isomorphism~\cite[Theorem~8.12 and Corollary~8.14]{EFDRR}, $\lambda_{\mathrm{BCOV}}^{12}\cong\bbL^{\chi(X)}$ as rational line bundles, where $\chi(X)$ is the Euler characteristic of a fiber. Pullback and use the isomorphism above therefore gives $[K_{\widetilde M}]=0$ in $\operatorname{Pic}(\widetilde M)\otimes\mathbb Q$, since  on $\widetilde M$ the tautological form $\Omega$ trivializes $\pi^*\bbL$.

\begin{Theorem}\label{thm:geometry-interpretation}
Let $s_i$ be flat holomorphic splittings on an open cover $\{V_i\}$ of $\widetilde M$. Under changes of flat splitting, the cyclic Fock bundles $\bbF_{s_i}$ with connections $\mathscr D^{\bbF,s_i}-\alpha^{s_i}$ descend to $(\mathbb W/J,\mathscr D^{\mathbb W/J})$. The local states $\Psi^{s_i}$ represent the global horizontal section $[1]$, whose value at $e=0$ in the local Fock realization is the CEI $\tau$-function
\[
 \tau^{s_i}=\exp\!\left(\sum_{g\ge2}\hbar^{g-1}
                              F_{g,0}^{\mathfrak X|_{V_i},s_i}\right).
\]
\end{Theorem}

\begin{proof}
By Lemma~\ref{lem:cyclic-fock}, the transition map on $V_{ij}$ sends $\rho_{s_i}(w)\Psi^{s_i}$ to $\rho_{s_j}(w)\Psi^{s_j}$. These maps satisfy the cocycle condition since they are induced by the identity on $\mathbb W/J$. In particular, the local sections $\Psi^{s_i}$ correspond to $[1]$. Evaluation at $e=0$ gives $\tau^{s_i}$, since every term with a marking vanishes there. More generally $\sigma_{s_i}(f)[1]$ evaluates to $f \tau^{s_i}$.

One can see the scalar cancellation directly on the overlap. In a common tangent frame $U_{ij}$ conjugates $e_a$ to $e_a-\sum_bB_{ij}^{ab}p_b$. The difference $U_{ij}\mathscr D^{\bbF,s_i}_vU_{ij}^{-1}-\mathscr D^{\bbF,s_j}_v$ commutes with every Weyl generator, since the two connections lift the same Weyl connection. Its scalar term comes from normally ordering the quadratic multiplication in~\eqref{eq:conn-fock-splitting}. Commuting $p_b$ past $e_c$ gives $-\tfrac12\operatorname{tr}(B_{ij}\circ C)(v)$. The derivative of $B_{ij}$ contributes a second derivative in $e$, and a linear change of tangent frame contributes a linear vector field. Neither has a scalar term. Thus~\eqref{eq:genus-one-overlap} gives
\[
 (\mathscr D^{\bbF,s_j}-\alpha^{s_j})U_{ij}
       =U_{ij}(\mathscr D^{\bbF,s_i}-\alpha^{s_i}).
\]
Since $U_{ij}\Psi^{s_i}=\Psi^{s_j}$, $U_{ij}$ agrees with the transition map above on the whole cyclic module.
\end{proof}

\section{Universal categorical enumerative invariants}\label{sec:universal-cei}

In this section, we consider an even larger moduli space
\begin{equation}\label{eq:extended-cy}
    \mathcal{P}:=\{(X,\Omega,s)\mid (X,\Omega)\in\widetilde M,\ s\text{ is a splitting of the Hodge filtration on }X\}.
\end{equation}
Following~\cite{AmoTu}, we call $\mathcal P$ the extended Calabi--Yau moduli space. The CEI define functions on $\mathcal P$. We study their variation along the fibers of $q$ to derive the universal holomorphic anomaly equation and finite generation.

\subsection{Moduli space of extended Calabi--Yau structures}\label{subsec:extended-cy-structures}

Fix a symplectic vector space $(V,\omega)$ of dimension $2(\mu+1)$ and an isotropic flag $F^3\subset F^2\subset V$ of dimensions $(1,\mu+1)$. Complete the filtration by $F^4=0$, $F^1=(F^3)^\perp$, and $F^0=V$. Let $P \subset {\sf Sp}(V, \omega)$ be the parabolic subgroup stabilizing the flag $F^\bullet$. The group $G$ is defined as the unipotent radical of $P$.

\begin{Lemma}\label{lem:unipotent-splittings}
The group $G$ acts freely and transitively on the space of symplectic splittings of $F^\bullet$. The Lie algebra $\mathfrak{g} = \mathrm{Lie}(G)$ consists of nilpotent endomorphisms $A \in \End(V)$ such that $\omega(Au, v) + \omega(u, Av) = 0$ and $A(F^p) \subset F^{p+1}$.
\end{Lemma}
\begin{proof}
A splitting is a choice of complement for $F^{p+1}$ in $F^p$ for each $p$, subject to the isotropy conditions of $\omega$. Any two such splittings differ by an automorphism of $V$ that preserves the flag, acts as the identity on the quotients $F^p/F^{p+1}$, and preserves $\omega$. This is precisely the definition of the unipotent radical of the symplectic parabolic subgroup stabilizing the flag.
\end{proof}

\begin{Theorem}\label{thm:relative-splitting-torsor}
For an algebraic family, the projection $q:\mathcal P\to\widetilde M$ is a torsor under the relative group of symplectic filtration automorphisms acting trivially on the associated graded. In a symplectic graded frame it is a principal $G$-bundle.
\end{Theorem}
\begin{proof}
Let $\mathcal G$ be this group of filtration automorphisms of $H^3$. Both $\mathcal G$ and the space of symplectic lifts of the graded pieces are defined by algebraic equations on bundle maps. Two lifts differ by exactly one element of $\mathcal G$, by Lemma~\ref{lem:unipotent-splittings}. The next proof gives local algebraic sections. A symplectic frame of the graded pieces identifies the group acting on the right on graded splittings with the fixed model $G$.
\end{proof}

In general, algebraic principal bundles are only locally trivial in the étale topology. However, the space of splittings enjoys a stronger property.

\begin{Theorem}\label{thm:zariski-splitting-torsor}
The splitting torsor $\mathcal P\to\widetilde M$ is locally trivial in the Zariski topology.
\end{Theorem}
\begin{proof}
Shrink to an affine open on which the graded Hodge bundles are free. Choose a complement to $F^3$ in $F^2$ and a lift of $(F^2)^\vee\simeq H^3/F^2$ to $H^3$. In a frame $v_i$ of $F^2$, let $\eta_i$ be the lifts of its dual frame, with $Q(v_i,\eta_j)=\delta_{ij}$. Replacing $\eta_i$ by $\eta_i-\tfrac12\sum_jQ(\eta_i,\eta_j)v_j$ makes their span isotropic while preserving the duality. This supplies an algebraic section. Translating that section by the relative group trivializes the torsor. The same construction gives the reference charts used in Section~\ref{subsec:finite-generation}.
\end{proof}

We now construct an Ehresmann connection on $q:\mathcal P\to\widetilde M$. On $\mathcal E:=q^*\pi^*\bbH$, the splitting at each point $(X,\Omega,s)$ gives the tautological decomposition
\[
 \mathcal E=U^3\oplus U^2\oplus U^1\oplus U^0,\qquad
 q^*\pi^*F^p\bbH=\bigoplus_{j\geq p}U^j.
\]
By Griffiths transversality, the pullback $\nabla^{\mathcal P}=q^*\widetilde{\nabla}$ of the Gauss--Manin connection lowers the Hodge index by at most one. Write
\[
 \nabla^{\mathcal P}=C^{\mathcal P}+D^{\mathcal P}+\Theta^{\mathcal P}.
\]
Here $C^{\mathcal P}$ is the degree $-1$ component induced by the Kodaira--Spencer action, $D^{\mathcal P}$ is the connection preserving each $U^p$, and $\Theta^{\mathcal P}$ is the sum of the components of positive degree. Since $\nabla^{\mathcal P}$ preserves the symplectic pairing, $\Theta^{\mathcal P}$ takes values in the bundle of strictly filtration-increasing infinitesimal symplectic endomorphisms. In a symplectic graded frame this bundle has fiber $\mathfrak g$.

\begin{Theorem}\label{thm:splitting-connection}
The kernel of $\Theta^\mathcal P$ is an Ehresmann connection for $q$. On every vertical tangent space $\Theta^\mathcal P$ is the infinitesimal change of splitting.
\end{Theorem}
\begin{proof}
At $\mathfrak p=(X,\Omega,s)$, choose a symplectic basis $(e_1,\ldots,e_{2\mu+2})$ of $\mathcal E_{\mathfrak p}$. For $\xi=(\xi_{ij})\in\mathfrak g$, the induced basis along the vertical curve $\mathfrak p(t)=\mathfrak p\cdot\exp(t\xi)$ is
\[
 (e_1(t),\ldots,e_{2\mu+2}(t))=(e_1,\ldots,e_{2\mu+2})\exp(t\xi).
\]
Since $q(\mathfrak p(t))$ is constant, the pull-back Gauss--Manin connection differentiates in the fixed space $\bbH_X$. Thus, for each $j$,
\[
 \left.\nabla^\mathcal P_{\dot{\mathfrak p}(t)}e_j(t)\right|_{t=0}
 =\sum_{i=1}^{2\mu+2}\xi_{ij}e_i .
\]
Since $\xi$ strictly raises the filtration index, the right-hand side lies entirely in the higher graded pieces. Taking the strictly grading-increasing component gives $\Theta^\mathcal P_{\dot{\mathfrak p}(0)}=\xi$.

Thus $\Theta^\mathcal P$ identifies the vertical tangent space with the space of strictly filtration-increasing infinitesimal symplectic maps. Its kernel gives a horizontal complement. The construction is intrinsic since the positive components are taken in the tautological decomposition. Right equivariance would require projection to strictly upper blocks to commute with conjugation. Already for the symplectic two-dimensional block,
\[
 A=\begin{pmatrix}0&0\\1&0\end{pmatrix},
 \qquad \mathbb{g}=\begin{pmatrix}1&b\\0&1\end{pmatrix},
 \qquad \mathbb{g}^{-1}A\mathbb{g}=\begin{pmatrix}-b&-b^2\\1&b\end{pmatrix},
\]
the upper block of $A$ vanishes and that of $\mathbb{g}^{-1}A\mathbb{g}$ need not vanish. Thus projection of the Gauss--Manin connection alone gives no principal-equivariance assertion.
\end{proof}

The flatness of the Gauss--Manin connection $\nabla^\mathcal{P}\circ \nabla^\mathcal{P}= 0$ implies that the connection form $\Theta^\mathcal{P}$ satisfies the following Maurer--Cartan equation:
$$ [D^\mathcal{P}+C^{\mathcal{P}},\Theta^\mathcal{P}]+\frac{1}{2}[\Theta^\mathcal{P},\Theta^\mathcal{P}] = -\frac{1}{2}[D^\mathcal{P}+C^{\mathcal{P}},D^\mathcal{P}+C^{\mathcal{P}}].$$
By consideration of the filtration index, we have $C^{\mathcal{P}}\circ C^\mathcal{P}=0$ and $[D^\mathcal{P},C^{\mathcal{P}}]=0$. Hence we deduce that
\[ [D^\mathcal{P}+C^{\mathcal{P}},\Theta^\mathcal{P}]+\frac{1}{2}[\Theta^\mathcal{P},\Theta^\mathcal{P}] = -R_{D^\mathcal{P}},\]
with $R_{D^\mathcal{P}}=D^\mathcal{P}\circ D^\mathcal{P}$ the curvature of the connection $D^\mathcal{P}$.

\subsection{The universal holomorphic anomaly equation}\label{subsec:universal-anomaly}

Recall the corrected CEI potential $\Psi^s$ defined by~\eqref{eq:Psi-s} in Section~\ref{subsec:construction-quantization}. By C\u{a}ld\u{a}raru--Tu~\cite[Proposition~6.13]{CTEffective}, a change of splitting acts on the total descendant potential by Givental quantization. For any two splittings $s,s'$ over $x=(X,\Omega)$, the restriction identity of Chang--Guo--Li~\cite[Lemma~6.9, (6.11) of the arXiv version]{CGL}, applied as in the proof of Lemma~\ref{lem:splitting-ideal}, gives in a fixed frame of $F=F^2H^3$
\begin{equation}\label{eq:relative-edge-form}
 \Psi^{s'}=\exp\!\left(-\frac{\hbar}{2}
 \sum_{a,b=0}^\mu B_{s,s'}^{ab}
 \frac{\partial^2}{\partial e_a\partial e_b}\right)\Psi^s .
\end{equation}
Here $B_{s,s'}$ denotes the symmetric tensor $B_{ij}$ of Section~\ref{subsec:relation-deformation-quantization} for $s_i=s$ and $s_j=s'$.

\begin{Theorem}\label{thm:universal-hae}
Restrict $\Theta^{\mathcal P}$ to the fibers of $q$. The following identities hold.
\begin{enumerate}
\item\label{item:universal-heat} The universal CEI potential satisfies the heat equation
\begin{equation}\label{eq:universal_hae}
 d^{\mathrm{vert}}\Psi^s
 =\frac{\hbar}{2}\sum_{a,b=0}^\mu
 Q(\Theta^{\mathcal P} e_a,e_b)
 \frac{\partial^2\Psi^s}{\partial e_a\partial e_b}.
\end{equation}
\item\label{item:universal-genus} For $g\geq2$ the universal holomorphic anomaly equation is
\[
 d^{\mathrm{vert}}\mathcal F_g
 =\frac12\sum_{a,b=0}^\mu Q(\Theta^{\mathcal P}e_a,e_b)
 \left(\partial_{x^a}\partial_{x^b}\mathcal F_{g-1}
 +\sum_{h=1}^{g-1}\partial_{x^a}\mathcal F_h\,
                  \partial_{x^b}\mathcal F_{g-h}\right).
\]
Here the derivatives in the period coordinates $x^a=Q(e_a,\Omega)$ are taken along a flat extension $s^{\mathrm{flat}}\colon V\to\mathcal P$ of $s$ near $x$, with $d\mathcal F_1=-\alpha^{s^{\mathrm{flat}}}$.
\end{enumerate}
\end{Theorem}
\begin{proof}
For~(\ref{item:universal-heat}), we compute the derivative of $B_{s,s'}$ in the second variable at $s'=s$. At $\mathfrak p=(x,s)$ write
\[
 F=U^3_{\mathfrak p}\oplus U^2_{\mathfrak p},\qquad
 L=U^1_{\mathfrak p}\oplus U^0_{\mathfrak p}.
\]
Thus $s=(T,L)$ with $T=U^2_{\mathfrak p}$ as in Lemma~\ref{lem:equiv-splitting}. Under $\phi^s$ we identify $T_{\widetilde M,x}\oplus T^\vee_{\widetilde M,x}$ with $F\oplus L$. Fix a basis $(f_0,\ldots,f_\mu)$ of $F$ with $f_0=\Omega$ and dual basis $(e_0,\ldots,e_\mu)$, so that $Q(e_a,f_b)=\delta^a_b$.

Keep $s$ fixed and vary $s'$ in $q^{-1}(x)$. Under $\phi^{s'}$ the covector $e_a$ is represented by
\[
 e_a(s')=e_a+\sum_c B_{s,s'}^{ac}f_c.
\]
Since $Q(e_a,e_b)=0$ and $Q(f_c,e_b)=-\delta^b_c$, pairing with the fixed $e_b$ gives $B_{s,s'}^{ab}=-Q(e_a(s'),e_b)$.

Along $q^{-1}(x)$ the pullback connection $\nabla^{\mathcal P}$ is ordinary differentiation in $H^3(X,\mathbb C)$. For a vertical vector $v$ at $\mathfrak p$ we have $C^{\mathcal P}(v)=0$ since $dq(v)=0$. The connection $D^{\mathcal P}$ preserves $U^1$ and $U^0$, hence $D^{\mathcal P}_v e_a\in L$. As $L$ is isotropic, $Q(D^{\mathcal P}_v e_a,e_b)=0$. Thus
\[
 \left.d^{\mathrm{vert}} B_{s,s'}^{ab}\right|_{s'=s}(v)
 =-Q\bigl(\nabla^{\mathcal P}_v e_a,e_b\bigr)
 =-Q\bigl(\Theta^{\mathcal P}(v)e_a,e_b\bigr).
\]
Since $B_{s,s}=0$, differentiating~\eqref{eq:relative-edge-form} in $s'$ at $s'=s$ gives~\eqref{eq:universal_hae}.

To prove~(\ref{item:universal-genus}), choose a basis $(f_1,\ldots,f_\mu)$ of $T$ at $(x,s)$ and extend $e_0,\ldots,e_\mu$ by parallel transport over a neighborhood $V\subset\widetilde M$ of $x$. As in Lemma~\ref{lem:flat-s}, their span $L$ and $T=F\cap e_0^\perp$ define a flat splitting $s^{\mathrm{flat}}\colon V\to\mathcal P$ with $s^{\mathrm{flat}}(x)=s$. Its image is horizontal by~\eqref{eq:flat-splitting-connection-form}. By Proposition~\ref{prop:genus-one-descent} we may choose $\mathcal F_1$ locally so that $d\mathcal F_1=-\alpha^{s^{\mathrm{flat}}}$. For this splitting,~\eqref{eq:flat-scalar} and~\eqref{eq:conn-fock-splitting} give
\[
 (\partial_{x^a}+\partial_{e_a})\log\Psi^{s^{\mathrm{flat}}}
 =\alpha^{s^{\mathrm{flat}}}(\partial_{x^a})-\frac{1}{2\hbar}\sum_{b,c}C_{abc}e_be_c.
\]
Since $\log\Psi^{s^{\mathrm{flat}}}|_{e=0}=\sum_{h\geq2}\hbar^{h-1}\mathcal F_h$ on $V$, comparing the constant and linear terms in $e$ and evaluating at $x$ gives
\begin{align*}
 \left.\partial_{e_a}\log\Psi^s\right|_{e=0}
 &=-\sum_{h\geq1}\hbar^{h-1}\partial_{x^a}\mathcal F_h,\\
 \left.\partial_{e_a}\partial_{e_b}\log\Psi^s\right|_{e=0}
 &=\sum_{h\geq1}\hbar^{h-1}\partial_{x^a}\partial_{x^b}\mathcal F_h.
\end{align*}
Now divide~\eqref{eq:universal_hae} by $\Psi^s$, set $e=0$ and compare the coefficients of $\hbar^{g-1}$.
\end{proof}

\noindent\emph{The complex-conjugate splitting.}
Choose a local holomorphic volume form $\Omega$ and set $\sigma(t)=(X_t,\Omega_t,s^{\sf BT}_t)$ and $F_g=\sigma^*\mathcal F_g$ for $g\geq2$. Since $q\circ\sigma$ is holomorphic, $v=(d\sigma(\partial_{\bar k}))^{1,0}$ is vertical and
\[
 \partial_{\bar k}F_g=(d^{\mathrm{vert}}\mathcal F_g)(v).
\]
By~\eqref{eq:gm-decomposition}, $\sigma^*\Theta^{\mathcal P}=\overline C$, so $\Theta^{\mathcal P}(v)=\overline C_{\bar k}$. In the frame~\eqref{eq:local-frame} the pairing~\eqref{eq:local-omega} gives
\[
 e_0=-g^{0\bar0}\overline\Omega,\qquad
 e_i=\sum_l g^{i\bar l}\overline f_l .
\]
Since $\overline C_{\bar k}e_0\in L$, the radial entries vanish. For $i,j>0$ we have
\[
 Q(\overline C_{\bar k}e_i,e_j)
 =-\sum_l g^{i\bar l}\overline C_{\bar k\bar l}^{j}
 =\overline C_{\bar k}^{ij}.
\]

Since $\sigma^*\Theta^{\mathcal P}$ has type $(0,1)$, the vectors $(d\sigma(\partial_i))^{1,0}$ are horizontal. By~\eqref{eq:local-frame} and homogeneity in $\Omega$, the marginal derivatives are
\[
 (DF_h)_i=\bigl(\partial_i+(2-2h)K_i\bigr)F_h,\qquad h\geq2.
\]
The periods $x^a$ are flat coordinates for the projection of $\widetilde\nabla$ to $F$ along $L$. On $\cH^{2,1}$ this projection agrees with $D$ in the marginal directions, since $C_i f_j\in\cH^{1,2}\subset L$. Thus the second derivatives give the covariant Hessian $D^2F_h$, with the Weil--Petersson connection on the cotangent index. In genus one we set $(DF_1)_i=-\alpha(f_i)$ by~\eqref{eq:fock-genus-one-form} and take the covariant derivative of this one-form.

Part~(\ref{item:universal-genus}) of Theorem~\ref{thm:universal-hae} now gives the BCOV holomorphic anomaly equation~\cite{BCOV}
\[
 \partial_{\bar k}F_g
 =\frac12\sum_{i,j=1}^\mu\overline C_{\bar k}^{ij}
 \left((D^2F_{g-1})_{ij}
       +\sum_{h=1}^{g-1}(DF_h)_i(DF_{g-h})_j\right),
 \qquad g\geq2.
\]
This is~\eqref{eq:hae1} at $n=0$.

\subsection{Finite generation of CEI}\label{subsec:finite-generation}

For $\xi\in\mathfrak g$, let $\xi^\#$ be the fundamental vector field of the right $G$-action in a local symplectic graded frame. By Theorem~\ref{thm:splitting-connection}, $\Theta^{\mathcal P}(\xi^\#)=\xi$. Thus~\eqref{eq:universal_hae} reads
\[
 \xi^\#\Psi^s=\frac{\hbar}{2}\sum_{a,b=0}^\mu
 Q(\xi e_a,e_b)\frac{\partial^2\Psi^s}{\partial e_a\partial e_b}.
\]
If $\xi^\#$ varies $T$ at fixed $L$, then $\xi L\subset L$ and the right-hand side vanishes. Since the choices of $T$ form an affine space, $\Psi^s$ in the fixed frame, and hence $\mathcal F_g$, depend only on $L$.

Over a chart $U\subset\widetilde M$ fix a reference splitting $s_0$ and a frame $(\Omega,f_1,\ldots,f_\mu)$ of $F^{2}$. Under $(\phi^{s_0})^{-1}$ the Lagrangian complement $L$ is the graph of the symmetric map $B_{s_0,s}\colon (F^{2})^\vee\to F^{2}$. In the chosen frame write
\[
 -B_{s_0,s}=
 \begin{pmatrix}
 -S & (S^j)\\
 (S^i) & (S^{ij})
 \end{pmatrix},\qquad S^{ij}=S^{ji}.
\]
In the splitting $s_0$, the block $(S^{ij})$ maps $U^1$ to $U^2$, the mixed blocks map $U^1$ to $U^3$ and $U^0$ to $U^2$, and $-S$ maps $U^0$ to $U^3$. The increases in the Hodge index give the weights $1,2,3$, respectively.

\begin{Theorem}\label{thm:finite-generation}
For $g\geq2$ the universal invariant $\mathcal F_g$ is independent of the complementary subspace to $F^3$ inside $F$ once the Lagrangian complement is fixed. On a chart as above it belongs to
\[
 \mathscr O(U)[S^{ij},S^i,S]_{\leq 3g-3},
 \qquad \deg S^{ij}=1,\quad \deg S^i=2,\quad \deg S=3,
\]
where the subscript denotes the weighted degree filtration. For an algebraic family and algebraic choices on $U$, the coefficients are regular. These local expressions give the same function on the space of splittings. Its homogeneity in the volume form is
\[
 \mathcal F_g(X,\lambda\Omega,s)=\lambda^{2-2g}\mathcal F_g(X,\Omega,s).
\]
\end{Theorem}
\begin{proof}
Apply~\eqref{eq:relative-edge-form} to $\Psi^{s_0}$, take the logarithm and set $e=0$. Expanding the exponential pairs the derivatives in all possible ways, and the logarithm selects connected graphs~\cite[Definition~4.64]{CoaIriFock}. The vertices are the Taylor coefficients of $\log\Psi^{s_0}$, including the genus-one correction $\log(1-e_0)$. Each edge contributes $-\hbar B_{s_0,s}^{ab}$, where $a,b$ label its ends. For a connected graph of genus $g$ with $E$ edges, the exponent of $\hbar$ is $E+\sum_v(g(v)-1)=g-1$. Stability gives only finitely many such graphs.

An end labeled by $0$ is radial and the other ends are marginal. Each edge has weight one plus the number of its radial ends. If $m_v$ denotes the number of marginal ends at a vertex $v$, the weight $w$ of a graph with $E$ edges satisfies
\[
 w=3E-\sum_v m_v,\qquad
 3g-3-w=\sum_v\bigl(3g(v)-3+m_v\bigr).
\]
Every nonzero genus-zero vertex has at least three marginal ends. Indeed, the dilaton equation removes radial insertions until either all remaining insertions are marginal or one reaches a three-point function containing $\Omega\psi$, which vanishes. Thus each summand is nonnegative, proving the bound.

For algebraic choices the vertex coefficients are regular by~\cite[Lemma~7.1]{ST}. The local polynomials agree on overlaps by~\eqref{eq:relative-edge-form}, and the homogeneity follows from the CEI rescaling law~\cite[Section~1.1]{ST}.
\end{proof}

\subsection{The mirror quintic example}\label{subsec:mirror-quintic}

The mirror quintic $X_\psi$ is a crepant resolution of the quotient of the Dwork hypersurface
\[
 W_\psi=\sum_{i=1}^5 x_i^5-5\psi\prod_{i=1}^5 x_i=0
 \qquad\text{in }\mathbb P^4
\]
by $\{(\zeta_i)\in\mu_5^5\mid\prod_i\zeta_i=1\}/\mu_5$. It has $h^{2,1}=1$. Put
\[
 V=\mathbb A^1_\psi\setminus\{\psi^5=1\},\qquad
 M=[V/\mu_5],\qquad U=V\times_M\widetilde M.
\]
The residue volume form $\omega_1$ of $W_\psi$ trivializes $\bbL$ on $V$. Thus $U=V\times\C^*$ with $\Omega=\lambda\omega_1$. For $\zeta\in\mu_5$ the change $x_1\mapsto\zeta^{-1}x_1$ induces $(\psi,\lambda)\mapsto(\zeta\psi,\zeta\lambda)$ on $U$.

We take $\partial_\psi$ at fixed $\lambda$. By the residue description of the Hodge filtration~\cite[Lemmas~3.9 and~3.11]{EFMmirror}, $(\Omega,\widetilde\nabla_{\partial_\psi}\Omega)$ is an algebraic frame of $F=F^2H^3$ on $U$, including $\psi=0$. Since $U$ is affine, the proof of Theorem~\ref{thm:zariski-splitting-torsor} gives an algebraic Lagrangian complement $L_0$ to $F$. Take $s_0=(\C\cdot\widetilde\nabla_{\partial_\psi}\Omega,L_0)$. In this frame write
\[
 -B_{s_0,s}=\begin{pmatrix}-S&S^\psi\\ S^\psi&S^{\psi\psi}\end{pmatrix}.
\]
We obtain the following two properties.
\begin{enumerate}
\item \emph{Universal holomorphic anomaly.} In the dual coordinates $e_0,e_\psi$, part~(\ref{item:universal-heat}) of Theorem~\ref{thm:universal-hae} gives, at fixed $(\psi,\lambda)$,
\[
 d^{\mathrm{vert}}\Psi^s
 =\frac{\hbar}{2}\left(
 d^{\mathrm{vert}}S^{\psi\psi}\frac{\partial^2}{\partial e_\psi^2}
 +2\,d^{\mathrm{vert}}S^\psi\frac{\partial^2}{\partial e_0\partial e_\psi}
 -d^{\mathrm{vert}}S\frac{\partial^2}{\partial e_0^2}
 \right)\Psi^s .
\]
\item \emph{Finite generation.} For $g\geq2$, Theorem~\ref{thm:finite-generation} gives the Yamaguchi--Yau bound~\cite{YY}
\[
 \mathcal F_g\in\mathscr O(U)[S^{\psi\psi},S^\psi,S]_{\leq 3g-3},
 \qquad \mathscr O(U)=\C[\psi,(1-\psi^5)^{-1},\lambda^{\pm1}].
\]
The three generators have weights $1,2,3$, respectively. Writing $w=\psi^5$, we have $\mathscr O(M)=\C[w,(1-w)^{-1}]$ and $\mathscr O(\widetilde M)=\mathscr O(U)^{\mu_5}$.
\end{enumerate}

\noindent\emph{The monodromy weight splitting.}
Put $z=(5\psi)^{-5}$ and let $W_\bullet$ be the monodromy weight filtration at $z=0$. On a sector near $z=0$ choose a flat basis $(e_0,e_1)$ of $W_2$ with $e_0$ spanning $W_0$. For $x^a=Q(e_a,\Omega)$ take the mirror coordinate $t=x^1/x^0$ normalized by $2\pi i\,t=\log z+770z+O(z^2)$~\cite[Propositions~5.3--5.4]{EFMmirror}. On the slice $x^0=1$ take the reference splitting
\[
 s^W=(F\cap W_0^\perp,W_2)=(\C\cdot\widetilde\nabla_{\partial_t}\Omega,W_2).
\]
Write $S^{tt},S^t,S$ for the coordinates of Section~\ref{subsec:finite-generation} in the frame $(\Omega,\widetilde\nabla_{\partial_t}\Omega)$. Put $F_h^W(t)=\mathcal F_h(X_t,\Omega_t,s^W_t)$ for $h\geq2$ and choose $F_1^W$ locally by $dF_1^W=-\alpha^{s^W}$. The $S^{tt}$ component of Theorem~\ref{thm:universal-hae}(\ref{item:universal-genus}) is
\[
 \left.\frac{\partial\mathcal F_g}{\partial S^{tt}}\right|_{s^W}
 =\frac12\left(\frac{d^2F_{g-1}^W}{dt^2}
 +\sum_{h=1}^{g-1}\frac{dF_h^W}{dt}\frac{dF_{g-h}^W}{dt}\right),\qquad g\geq2 .
\]
The derivative on the left is taken at fixed $(X,\Omega)$ before setting $S^{tt}=S^t=S=0$.
See Alim--Movasati--Scheidegger--Yau~\cite[Eq.~(15)]{AMSY} for the algebraic B-model equation and Chang--Guo--Li~\cite[Theorem~7.3, Eq.~(7.4) of the arXiv version]{CGL} for the normalized quintic Gromov--Witten equation.

\end{document}

%% file: defs.tex
\newcommand{\cH}{{\mathcal H}}
\newcommand{\cW}{{\mathcal W}}

\newcommand{\sL}{{\mathcal L}}

\newcommand{\cC}{{\mathscr C}}

\newcommand{\cF}{{\mathscr F}}

\newcommand{\cO}{{\mathscr O}}

\newcommand{\cV}{{\mathcal V}}

\newcommand{\res}{{\mathsf{res}}}
\newcommand{\hres}{{\mathsf{hres}}}

\newcommand{\bbH}{\mathbb{H}}

\newcommand{\bbL}{\mathbb{L}}

\newcommand{\bbF}{\mathbb{F}}

\newcommand{\GM}{\mathsf{GM}}

\newcommand{\Muk}{{\sf Muk}}

\newcommand{\db}{\overline{\partial}}

\newcommand{\ra}{\rightarrow}

\DeclareMathOperator{\Hom}{Hom}
\DeclareMathOperator{\End}{End}

\DeclareMathOperator{\id}{id}

\DeclareMathOperator{\KS}{KS}

\renewcommand{\phi}{\varphi}

\newsavebox{\sembox}
\newlength{\semwidth}
\newlength{\boxwidth}

\newsavebox{\lbox}
\newlength{\lwidth}
\newlength{\lboxwidth}

\newtheorem{Theorem}{Theorem}[section]

\newtheorem{Example}{Example}[section]
\newtheorem{Lemma}{Lemma}[section]
\newtheorem{Proposition}{Proposition}[section]
\theoremstyle{definition}
\newtheorem{Definition}{Definition}[section]
\theoremstyle{remark}
\newtheorem{Remark}{Remark}[section]

\makeautorefname{Theorem}{Theorem}
\makeautorefname{Conjecture}{Conjecture}
\makeautorefname{Lemma}{Lemma}
\makeautorefname{Proposition}{Proposition}
\makeautorefname{Definition}{Definition}
\makeautorefname{Remark}{Remark}
\makeautorefname{Example}{Example}

\makeatletter
\let\c@Lemma\c@Theorem
\let\c@Conjecture\c@Theorem
\let\c@Proposition\c@Theorem
\let\c@Definition\c@Theorem
\let\c@Remark\c@Theorem
\makeatother